\documentclass{article}
\usepackage[pctex32]{graphics}
\usepackage{amssymb}
\usepackage{latexsym}
\usepackage{epsfig} 
\usepackage{multirow} 
\usepackage{pstricks}
\usepackage{float}
\usepackage{epstopdf}
\usepackage{mathrsfs}
\usepackage{soul}

\usepackage{amsmath}
\usepackage{amssymb}
\usepackage{relsize}
\usepackage{multirow}

\usepackage{graphicx}
\usepackage{multicol} 

\usepackage{times}
\usepackage{epstopdf}

\newtheorem{definition}{Definition}[section]

\definecolor{Red}{rgb}{1,0.,0.}

\usepackage{fancyhdr}
\usepackage{setspace}

\usepackage{hyperref}
\usepackage{mathtools}
\usepackage{algorithm}
\usepackage[dvipsnames]{xcolor}
\usepackage{algorithmic}
\usepackage{placeins}
\newcommand{\R}{{\mathbb R}}

\newcommand{\bx}{{\boldsymbol x}}
\newcommand{\bz}{{\boldsymbol z}}
\newcommand{\by}{{\boldsymbol y}}
\newcommand{\bb}{{\boldsymbol b}}
\newcommand{\bu}{{\boldsymbol u}}
\newcommand{\bv}{{\boldsymbol v}}
\newcommand{\bw}{{\boldsymbol w}}
\newcommand{\be}{{\boldsymbol e}}

\newcommand{\bq}{{\boldsymbol q}}
\newcommand{\br}{{\boldsymbol r}}
\newcommand{\ba}{{\boldsymbol a}}

\newcommand{\bzeta}{{\boldsymbol \zeta}}
\newcommand{\bbeta}{{\boldsymbol \beta}}
\newcommand{\bX}{{\boldsymbol X}}

\newcommand{\mS}{{\mathsf S}}
\newcommand{\mB}{{\mathsf B}}
\newcommand{\mP}{{\mathsf P}}
\newcommand{\mT}{{\mathsf T}}
\newcommand{\mA}{{\mathsf A}}

\newcommand{\mI}{{\mathsf I}}
\newcommand{\mC}{{\mathsf C}}

\newcommand{\mX}{{\mathsf X}}
\newcommand{\mV}{{\mathsf V}}
\newcommand{\mU}{{\mathsf U}}
\newcommand{\mO}{{\mathsf O}}

\newcommand{\mL}{{\mathsf L}}

\newcommand{\mG}{{\mathsf G}}
\newcommand{\mM}{{\mathsf M}}
\newcommand{\mSigma}{{\mathsf \Sigma}}
\newcommand{\mGamma}{{\mathsf \Gamma}}
\newcommand{\mOmega}{{\mathsf \Omega}}

\title{GSVD-Guided Spotlight Inversion with Priorsketching}
\author{D Calvetti$^1$ \and M Sabat\'{e} Landman$^2$ \and E Somersalo$^1$} 

\date{$^1$Case Western Reserve University\\
Department of Mathematics, Applied Mathematics and Statistics\\
Cleveland, OH, USA \\ 
$^2$ University of Warwick\\
Department of Mathematics\\
Coventry, UK}

\begin{document}

\maketitle

\begin{abstract}
 The main goal of linear inverse problems is to estimate an unknown variable from indirect and noisy observations. In many important applications the measured data depends on all components of the unknown parameter, however only a small portion of them is of primary interest. Recently orthogonal projection have been used to design spotlight inversion, which reduced the inversion to the portion of interest compensating for the error introduced by the model reduction. The selection of the range of the projectors is very important for the quality of the results and for the computational complexity of the method. In this paper we employ the generalized singular value decomposition (GSVD) to analyze the interplay between the portion of the unknown of interest and its complement and to guide the selection of the range of the orthogonal projectors.  We show in the context of GSVD priorsketching can be very effective at promoting subspace separation and for reducing the computational burden. The performance of the proposed GSVD-guided spotlight inversion with priorketching is illustrated by applying it to a local tomography problem and to a time dependent electroencephalography (EEG) application. 
\end{abstract}

\section{Introduction}

The main goal of inverse problems is to estimate an unknown variable from indirect and noisy observations. In several applications such as medical imaging, the unknown is a discretized approximation of a spatially distributed parameter with possible time dependency, significantly increasing the dimensionality of the model to the point of straining the computing resources for the numerical solution of the problem. It is not uncommon that the measured data depends on all components of the discretized unknown parameter, however only a small portion of them is of primary interest. This is the case, for example, in local cardiac tomography \cite{spyra1990computed}, in which the object of interest is the heart and possibly its immediate surroundings, yet the full tomographic data depend on the absorption properties of the full thorax, most of which is of little interest. In applications where the region of interest (ROI) is a small portion of the unknown, it is natural to seek to reduce the  complexity of the problem by finding algorithms to restrict the inversion to the ROI while compensating for the modeling error induced by such reduction.
The model reduction is particularly relevant for applications in which the target changes in time, such as the heart during the cardiac cycle \cite{katsevich2011local}.
Recently this questions has been answered for linear inverse problems by proposing spotlight inversion \cite{Calvetti2026spotlight1} by orthogonal projections. The core idea of the spotlight inversion by orthogonal projections can be summarized as follows. 

Consider a linear observation model with additive noise
\begin{equation}\label{eq:linObs}
 \bb = \mA \bz + \be,
 \end{equation}
 where $\mA\in\R^{m\times n}$ and $\be$ is a noise vector. Assume further that we are interested in only some of the components of the vector of unknowns $\bz\in\R^n$, which we can assume without loss of generality to be the first $k$ ones. Denoting by $\bz_1$ the portion of $\bz$ of interest, and by $\bz_2$ the remainder, naturally induces a partition of both the vector $\bz$ and of the matrix $\mA$,
 \[
  \mA = \left[\begin{array}{cc} \mA_1 & \mA_2\end{array}\right] \in\R^{m\times k}\times \R^{m\times (n-k)}, \quad \bz = \left[\begin{array}{c} \bz_1 \\ \\ \bz_2\end{array}\right] \in\begin{array}{l} \R^k \\ \times \\ \R^{n-k} \end{array}.
 \] 
To account separately for the contributions to the right hand side coming from $\bz_1$ and from its complement, we write the observation model as
\begin{equation}\label{eq:model}
 \bb = \mA_1 \bz_1 + \mA_2 \bz_2 + \be.
\end{equation}
Assuming, for simplicity, that the range of $\mA_2$ is a proper subspace of $\R^m$, ${\rm dim}\big({\mathcal R}(\mA_2)\big)<m$, denote by $\mP:\R^m\to {\mathcal R}(\mA_2)$ the orthogonal projector onto the range of $\mA_2$ and by $\mP_\perp = \mI- \mP$ the orthogonal projector onto the ${\mathcal N}(\mA_2^\mT)$, which is the orthogonal complement of ${\mathcal R}(\mA_2)$. Applying $\mP_\perp$ to both sides of (\ref{eq:model}) and observing that $\mP_\perp \mA_2 = 0$, we obtain the reduced model
 \[
  \underbrace{\mP_\perp \bb}_{=\bb'} = \underbrace{\mP_\perp \mA_1}_{=\mA_1'} \bz_1 + \underbrace{\mP_\perp \be}_{=\be'}, 
 \]
 which we write concisely as
 \begin{equation}\label{eq:deflated}
  \bb' = \mA_1' \bz_1 + \be',
 \end{equation} 
highlighting the fact that the right hand side in the projected model is only a function of $\bz_1$. 

The assumptions leading to the projected observation model formulation (\ref{eq:deflated}) are not warranted for several classes of linear inverse problems. In many applications with few observations and a given ROI, the range of $\mA_2$ may well be the full space $\R^m$, in which case the projector $\mP_\perp = 0$, hence making (\ref{eq:deflated}) meaningless. Moreover, even in the case that the range of $\mA_2$ is a proper subspace of $\R^m$, if it contains the range of $\mA_1$, the operator $\mA_1'$ will be the zero matrix. 

In general, if ${\mathcal R}(\mA_1)\cap {\mathcal N}(\mA_2^\mT)\neq \{0\}$, the orthogonal projection onto the orthocomplement of $\mathcal{R}(\mA_2)$ may result in a loss of signal, lowering the signal-to-noise ratio (SNR), with the actual decay depending on the angle between the ranges of $\mA_1$ and $\mA_2$. In \cite{Calvetti2026spotlight1} these problems are addressed by replacing the projector $\mP$ with a low rank approximation based on the SVD of the matrix $\mA_2$, suggesting a computationally viable criterion for choosing the rank of the approximate projector. In the same article, the relation between spotlight inversion by orthogonal projections and Bayesian marginalization technique is also investigated, and the performance of the approximate orthogonal projector  approach is illustrated with computed examples.

The spotlight inversion idea for linear inverse problems was revisited in \cite{calvetti2026spotlight2}  interpreting $\mA_1 \bz_1$ as a reduced model, and considering the {\em clutter term} $\mA_2 \bz_2$ in the framework of Bayesian approximation error (BAE) \cite{kaipio2005statistical}.  This approach led to an alternative way of reducing the complexity of the original problem, approximating the modeling error through its Karhunen-Lo\'{e}ve expansion that is evaluated by random sampling from the prior distribution. In the same outline, connection with the randomized linear algebra was established, as the BAE relies on random draws from the prior, leading to the concept of {\em priorsketching} of the matrix $\mA_2$.

As emphasized in \cite{Calvetti2026spotlight1,calvetti2026spotlight2}, determining the range the orthogonal projector at the basis of spotlight inversion remains a question of great interest, because of its important role in determining the quality of the solution and the computational complexity of underlying numerical schemes. In particular, the spotlight inversion by orthogonal projectors is completely based on the properties of the matrix $\mA_2$, and it is oblivious of the properties of $\mA_1$, or the mutual relationship between the ranges of the two matrices. This article aims at filling that gap. 
We exploit the power of the generalized singular value decomposition (GSVD) to further our understanding of the spotlight inversion: exploring the connection between the portion of the range of the linear operator related to the signal of the ROI, and the range of the linear operator contributing to the clutter portion of the signal. Moreover, since the GSVD may be computationally demanding, we show that priorsketching can be very effective at reducing the computational burden of the GSVD calculation for large scale problems.

The remainder of this paper is organized as follows. In
section~\ref{sec:GSVD}, we review the GSVD and in particular, we adapt it to the current setting as a tool for range splitting of the two matrices.
In section~\ref{sec:oblique}, we show that spotlight inversion can be defined in terms of oblique rather than orthogonal projections, following the idea of using oblique projectors  for signal separation \cite{ainsleigh1997observations,behrens1994signal}. In the same section, we review the computation of the oblique projectors.  In section~\ref{sec:model reduction}, we review the idea of priorsketching, and discuss how it can be viewed as an effective method for model reduction. More specifically, we  show that while priorsketching may not be suitable for fully characterizing the range of the matrix $\mA_1$, it can be very effective for capturing the range of the clutter contribution, thus providing a strong tool for model reduction and a way to alleviate the computational challenges of the GSVD.  
 In section~\ref{sec:examples}, we apply the  ideas presented in this paper to different computed examples, a signal deblurring problem, local X-ray tomography inverse problem and high-definition electroencephalography time series data filtration.  


\section{The generalized singular value decomposition (GSVD)}
\label{sec:GSVD}

Spotlight inversion by orthogonal projection is based on the idea of orthogonally projecting the original linear system onto the orthogonal complement of the span of the columns of the matrix corresponding to the portion of the unknown which is not of interest. In practice, often a low rank approximation of the orthogonal projector is used instead of the exact projector. 
In \cite{Calvetti2026spotlight1} the singular value decomposition of the matrix $\mA_2$ is suggested to build the exact or approximate projector. While the SVD is an excellent tool for constructing optimal low rank approximations of $\mA_2$, when the ranges of $\mA_1$ and $\mA_2$ have a nontrivial intersection, it may be desirable to design an approximate orthogonal projector taking into account the overlap of the two ranges.

A suitable tool for  generalizing the SVD by decomposing simultaneously a pair of matrices is the generalized singular value decomposition (GSVD), first introduced as $\mB$-singular value decomposition by van Loan in 1976 \cite{van1976generalizing} to compute the square roots of the eigenvalues of positive semi-definite symmetric matrix pencils $\mA^\mT \mA - \lambda \mB^\mT \mB$, and subsequently generalized and analyzed by Paige and Saunders \cite{paige1981towards}. Before describing how the GSVD can be used in the context of spotlight inversions, we briefly review its properties and explain what information each factor carries about the pair of matrices undergoing the decomposition. The following is the standard definition of GSVD.

\begin{definition}[Generalized Singular Value Decomposition]
    Given two matrices \(A \in \mathbb{R}^{m \times n}\) and \(B \in \mathbb{R}^{p \times n}\) with the same number of columns, there exist two orthogonal matrices $\mU \in \R^{m \times m},\;  \mV \in \R^{p \times p} $, two diagonal matrices with nonnegative entries $\Sigma_\mA \in \R^{m \times n}, \; \Sigma_\mB \in \R^{p \times n}$  and a nonsingular matrix $\mX \in \R^{n \times n}$ such that 
    \begin{equation}\label{def:GSVD}
    \mA = \mU \Sigma_\mA \mX^\mT, \quad 
    \mB = \mV \Sigma_\mB \mX^\mT
    \end{equation}
    where $\Sigma_\mA^\mT \Sigma_\mA + \Sigma_\mB^\mT \Sigma_\mB = \mI_n$.  
\end{definition}

We are not going into further details concerning the matrices $\Sigma_\mA$ and $\Sigma_\mB$ here, as they will be
analyzed in more detail in the context of the modification
for the application of interets in the next subsection.
In general, the tradeoff of considering the two matrices $\mA$ and $\mB$ together rather than individually, is that the matrix $\mX$ shared by their GSVD  is nonsingular but not orthogonal. The nonorthogonality of $\mX$ means that it may be ill-conditioned and in some applications numerically rank deficient, a factor that needs to be taken into consideration in our application. 

It is straightforward to see that if the matrix $\mB$ is the identity matrix, the matrix $\mX$ can be chosen to be orthonormal and we obtain the SVD of $\mA$.
In the context of linear inverse problems the GSVD can be used to guide the selection of the Tikhonov regularization parameter of linear systems of the form (\ref{eq:linObs}) with a regularization operator $\mB$; see, e.g. \cite{golub2013matrix}. In the next section we explain how to bring the GSVD into spotlighting. Since the dimensions of the ranges of $\mA_1$ and $\mA_2$ change from  application to application, as does how the the subspaces ${\mathcal{R}}(\mA)$, ${\mathcal{R}}(\mA_1)$ and ${\mathcal{R}}(\mA_2)$ are related to each other, we will consider all possible configurations and how the GSVD is affected.

\subsection{Range splitting via GSVD }
In this section, we adopt the idea of using GSVD for splitting the range of the matrix $\mA$ between the ranges of $\mA_1$ and $\mA_2$.
Consider the full matrix $\mA\in\R^{m\times n}$ and block partition its columns so that,
\[
 \mA = \left[\begin{array}{cc} \mA_1 & \mA_2\end{array}\right], \quad \mA_j\in\R^{m\times n_j}, \quad j=1,2,
\]
where $n_1+n_2 = n$. Since the matrices $\mA_1$ and $\mA_2$ have the same number of rows, we compute the  GSVD of their transposes and get
\begin{eqnarray}
\mA_2^\mT &=& \mU\mC\mX^\mT, \label{eq:GSVD A2}\\
 \mA_1^\mT &=& \mV\mS\mX^\mT, \label{eq:GSVD A1}
\end{eqnarray}
where $\mU\in\R^{n_1\times n_1}$ and $\mV\in\R^{n_2\times n_2}$ are orthogonal matrices. While, ideally, $\mX\in \R^{m\times m}$ is an invertible matrix, the number of linearly independent columns in $\mX$ depends in practice on the numerical range of $\mA$, thus we write here $\mX\in\R^{m\times r}$, where $r\leq m$. When computing the decomposition numerically, the numerical rank $r$ may coincide with the numerical rank found by using other algorithms such as QR-decomposition. 

The matrices $\mC$ and $\mS$ have sizes $\mC\in\R^{n_1\times r}$ and $\mS\in\R^{n_2\times r}$, are diagonal matrices, and have the property that
\[
 \mC^\mT\mC + \mS^\mT\mS = \mI_r.
\] 
The  entries of $\mC$ defining the generalized singular values are in increasing order, and the corresponding entries of $\mS$ are in decreasing order, 
\[
0\leq c_1\leq c_2\leq \ldots c_{{\rm min}(n_1,r)}\leq 1, \quad
1\geq s_1\geq s_2\geq \ldots s_{{\rm min}(n_2,r)}\geq 0.
\]
There are several more or less equivalent definitions of the GSVD; the notations in this section follow the conventions of Matlab's GSVD, the call {\tt [U,V,X,C,S] = gsvd(A\_2',A\_1')} yielding the decomposition (\ref{eq:GSVD A2})-(\ref{eq:GSVD A1}).

Applying the transpose on (\ref{eq:GSVD A2})-(\ref{eq:GSVD A1}), we get the representations
\begin{eqnarray}
\mA_2 &=& \mX\mC^\mT\mU^\mT, \label{GSVDT2}\\
 \mA_1 &=& \mX\mS^\mT\mV^\mT. \label{GSVDT1}
\end{eqnarray}
Observe that the columns of the matrix $\mX$ form a non-orthogonal basis of the range of $\mA$ in image space $\R^m$. The intuition is that the first columns $\bx_j$ of $\mX$ concentrate on the range of $\mA_1$ and the last columns on the range of $\mA_2$, as pointed out below, and we analyze all different possible dimensional configurations. We proceed by first considering the  underdetermined cases, then the overdetermined ones.

{\bf Case I:} $n=n_1+n_2\leq m$, and assume that the range of $\mA_1$ and $\mA_2$ intersect trivially. This is the genuinely overdetermined case. In this case, it turns out, we have
\[
 \mC^\mT = \left[\begin{array}{c}
 \mO_{(m-n_2)\times n_2} \\ \mI_{n_2}
 \end{array}
 \right]\in\R^{m\times n_2}, \quad
 \mS^\mT = \left[\begin{array}{c} 
  \mI_{n_1} \\
 \mO_{(m-n_1)\times n_1}
 \end{array}
 \right]\in\R^{m\times n_1}.
\]
In this case, the matrix $\mX$ cannot  be square matrix unless $n=m$ and $\mA$ is full range, $r=m$, since a basis of the range of $\mA$ that cannot exceed $n_1+n_2$ in dimension, i.e., $\mX$ is of size $m\times(n_2+n_1)$,  In this case, we partition $\mX$ as
\[
 \mX = \left[
 \begin{array}{cc} \mX_1 & \mX_2
 \end{array}
 \right], 
\]
where
\[
 \mX_1 \in\R^{m\times n_1}, \quad {\mathcal R}(\mA_1) = {\rm span}(\mX_1),
\] 
and
\[
 \mX_2 \in\R^{m\times n_2}, \quad {\mathcal R}(\mA_2) = {\rm span}(\mX_2).
\]

In this case, $\mU\in\R^{n_1\times n_1}$ and $\mV\in\R^{n_2\times n_2}$ are orthogonal matrices.
We introduce the concepts
\begin{eqnarray*}
    \R^{n_1}\ni\bz_1 &=&\mbox{signal-generating vector,}\\
    \R^{n_2}\ni\bz_2 &=&\mbox{clutter-generating vector,}
\end{eqnarray*}
and further
\[
 \bzeta_1 = \mV^\mT\bz_1, \quad \bzeta_2 = \mU^\mT\bz_2.
\]
Consequently, GSVD splits the data neatly in signal and clutter as
\[
\mA\bz = \mX_1\bzeta_1 + \mX_2\bzeta_2.
\]

{\bf Case II:} $m<n = n_1+n_2$. In this case, if we assume that $\mA$ has full row rank, ${\mathcal R}(\mA) =\R^m$, $\mX\in\R^{m\times m}$ and is invertible.  In practice, as pointed out, when we compute the GSVD, it often happens that $\mX\in\R^{m\times r}$ where $r<m$. We refer to $r$ as the (numerical) rank of $\mA$. 

Here, depending on the relative sizes of $n_1$ and $n_2$, different partitioning patterns of the matrix $\mX$ occur. We distinguish four different subcases.

{\bf Case II.1:} $n_1,n_2\leq r \leq n = n_1+n_2$. In this case, the spotlight domain is small enough to make the projected problem overdetermined, while the full problem is underdetermined, hence, $\mX\in\R^{m\times r}$. Consider the two diagonal matrices
\[
 \mSigma = \left[
 \begin{array}{ccc} \sigma_1 &&\\ & \ddots &\\
 && \sigma_k
 \end{array}\right], \quad
 \mGamma = \left[
 \begin{array}{ccc} \gamma_1 &&\\ & \ddots &\\
 && \gamma_k
 \end{array}\right], \quad k = n-r,
\]
where
\begin{equation}\label{ordering}
0\leq \gamma_1\leq \ldots\leq \gamma_k\leq 1, \quad
1\geq \sigma_1\geq \ldots\geq \sigma_k\geq 0, \quad \gamma_j^2+\sigma_j^2 = 1,
\end{equation}
and define the matrices 
\[
\mS^\mT = \left[\begin{array}{cc} \mI_{n_1-k} & \mO_{(n_1-k)\times k} \\
 \mO_{k\times(n_1-k)}&  \mSigma  \\
 \mO_{(r-n_1)\times (n_1-k)} & \mO_{(r-n_1)\times k}  
 \end{array}\right] \in\R^{r\times n_1}, \quad
 \mC^\mT = \left[\begin{array}{cc} \mO_{(r-n_2)\times k}  & \mO_{(r-n_2)\times(n_2-k)} \\
  \mGamma & \mO_{k\times(n_2-k)}\\
 \mO_{(n_2-k)\times k} & \mI_{n_2-k}
 \end{array}\right] \in\R^{r\times n_2}.
\]
Since $n_1-k =r -n_2$ and $n_2-k = r-n_1$,
\[
 \mS^\mT\mS = \left[\begin{array}{ccc} \mI_{r-n_2} & & \\ & \mSigma^2 & \\  && \mO_{r-n_1}\end{array}\right], \quad 
  \mC^\mT\mC = \left[\begin{array}{ccc} \mO_{r -n_2} & & \\ & \mGamma^2 & \\  && \mI_{r-n_1}\end{array}\right],
\] 
We may divide the columns of $\mX$ in three batches,
 \[
 \mX = \left[
 \begin{array}{ccc} \mX_1 & \mX_\cap &  \mX_2
 \end{array}
 \right],
\]
where
\[
\mX_1 \in\R^{m\times(r-n_2)}, \quad
\mX_2 \in\R^{m\times(r-n_1)}, \quad
\mX_\cap \in\R^{m\times k}.
\]
The columns $\mX_1$ represent purely signal, and columns of $\mX_2$ purely of clutter, while the columns of $\mX_\cap$ represent a mixture of signal and clutter. The first columns of $\mX_\cap$ are more related to the signal, while the last columns represent more the clutter. 
Indeed, by defining again $\bz_1\in\R^{n_1}$ and $\bz_2\in\R^{n_2}$ as in the previous case, and writing
\[
\bzeta_1 = \mU^\mT \bz_1 = \left[\begin{array}{c} \bzeta_1' \\ \bzeta_1''
\end{array}
\right], 
\quad  
\bzeta_2 = \mV^\mT \bz_2 = \left[\begin{array}{c} \bzeta_2'' \\ \bzeta_2'
\end{array}
\right],
\]
where $\bzeta_1',\bzeta_2'\in\R^k$ and
$\bzeta_1''\in\R^{n_1-k}$, $\bzeta_2''\in\R^{n_2-k}$, we have
\[
\mA\bz = \mX_1\bzeta_1'' +\mX_2\bzeta_2''
+\mX_\cap\big(\mGamma\bzeta_1'+\mSigma\bzeta_2'\big).
\]
We may associate to each column of $\mX$ two weights, the diagonal entries of the matrix $\mS^\mT \mS$ and those of $\mC^\mT \mC$, 
\begin{equation}\label{diag weights}
 {\rm diag}(\mS^\mT\mS) =\left[\begin{array}{ccc} s_1^2 & \cdots & s_r^2\end{array}\right], \quad  {\rm diag}(\mC^\mT\mC)
 =\left[\begin{array}{ccc} c_1^2 & \cdots & c_r^2\end{array}\right], \quad s_j^2 + c_j^2 = 1.
 \end{equation}

Observe that if $n=r$, the mixed columns vanish.

{\bf Case II.2:} $n_1\leq r<n_2$. In this case, the original problem is effectively underdetermined ($r<n$), while the spotlight problem is  overdetermined ($r>n_1$).
The matrix $\mS^\mT\in\R^{r\times n_1}$ is of the form
\[
\mS^\mT = \left[\begin{array}{c} \mSigma \\ \mO_{(r-n_1)\times n_1}\end{array}\right], \quad \mSigma \in\R^{n_1\times n_1},
\]
while $\mC^\mT \in \R^{r\times n_2}$ is of the form
\[
 \mC^\mT = \left[\begin{array}{ccc} \mGamma & \mO_{n_1 \times (r-n_1)} & \mO_{n_1 \times (n_2-r)}  \\
 \mO_{(r-n_1)\times n_1} & \mI_{r-n_1} & \mO_{(r-n_1)\times(n_2-r)}
  \end{array}\right], \quad \mGamma\in\R^{n_1\times n_1},
 \] 
 where
 \[
  \mSigma = \left[
 \begin{array}{ccc} \sigma_1 &&\\ & \ddots &\\
 && \sigma_k
 \end{array}\right], \quad
 \mGamma = \left[
 \begin{array}{ccc} \gamma_1 &&\\ & \ddots &\\
 && \gamma_k
 \end{array}\right], \quad k = n_1,
\]
and the diagonal entries are ordered as in (\ref{ordering}).
In this case,
\[
 \mS^\mT\mS = \left[\begin{array}{cc} \mSigma^2 & \\ & \mO_{r-n_1}\end{array}\right], \quad
 \mC^\mT \mC = \left[\begin{array}{cc} \mGamma^2 & \\ & \mI_{r-n_1}\end{array}\right].
\]

We may partition $\mX$ as 
\[
 \mX = \left[\begin{array}{cc}
 \mX_\cap & \mX_2  \end{array}  \right],\quad \mX_\cap \in\R^{m\times n_1}, \quad \mX_2\in\R^{m\times (r-n_1),}
\]
where columns of $\mX_2$ contribute solely to the clutter, while those of $\mX_\cap$ contribute to both clutter and signal. 
The diagonal entries of these squared matrices are the weights $s_j^2$ and $c_j^2$ as in (\ref{diag weights}).

{\bf Case II.3:} $n_2\leq  r<n_1$. In this case, the original problem is underdetermined ($r<n$), while the spotlight problem is  overdetermined $(r<n_1)$. Here,
$\mS^\mT\in\R^{r\times n_1}$ has the structure
\[
\mS^\mT = \left[ 
\begin{array}{ccc} \mI_{r-n_2} & \mO_{(r-n_2)\times n_2} & \mO_{(r-n_2)\times (n_1-r)} \\
\mO_{n_2\times(r-n_2)} & \mSigma & \mO_{n_2\times(n_1-r)} 
\end{array}
\right],  \quad \mSigma \in\R^{n_2\times n_2},
\]
and
\[
 \mC^\mT = \left[\begin{array}{c}  \mO_{(r-n_2)\times n_2}  \\ \mGamma \end{array}
 \right], \quad \mGamma \in\R^{n_2\times n_2}.
 \]
 This time, since
 \[
  \mS^\mT\mS = \left[\begin{array}{cc}  \mI_{r-n_2} & \\ & \mSigma^2 \end{array}\right], \quad
   \mC^\mT\mC = \left[\begin{array}{cc}  \mO_{r-n_2}  & \\ & \mGamma^2  \end{array}\right].
 \] 
the partition is of the form
\[
\mX = \left[\begin{array}{cc}  \mX_1 & \mX_\cap\end{array}\right],
\]
where columns of $\mX_1$ contribute only to the signal, while columns of $\mX_\cap$ contribute to both parts, the weights $s_j^2$ and $c_j^2$ defined as before.

{\bf Case II.4:} $n_1,n_2>r$. Consider the genuinely underdetermined case. In this case, the diagonal matrices have the form
\[
\mS^\mT = \left[\begin{array}{cc} \mSigma & \mO_{r\times(n_1-r)}\end{array}\right], \quad
\mC^\mT = \left[\begin{array}{cc} \mGamma & \mO_{r\times(n_2-r)}\end{array}\right],
\]
where
\[
 \mSigma = \left[\begin{array}{ccc} \sigma_1^2 &&\\ &\ddots&\\ && \sigma_r\end{array}\right], \quad
  \mGamma = \left[\begin{array}{ccc} \gamma_1^2 &&\\ &\ddots&\\ && \gamma_r\end{array}\right],
 \]
 and
 \[
  \mS^\mT\mS = \mSigma^2, \quad \mC^\mT\mC =  \mGamma^2.
 \] 
and we may write a reduced form of the GSVD,
\begin{eqnarray}
\mA_1 &=& \mX\mSigma \mV_r^\mT, \\
 \mA_2 &=& \mX\mGamma \mU_r^\mT. 
\end{eqnarray}
where
\[
  \mV_r = \left[ \begin{array}{ccc} \bv_1 & \cdots & \bv_r\end{array}
 \right]\in\R^{n_1\times r},\quad
 \mU_r = \left[ \begin{array}{ccc} \bu_1 & \cdots & \bu_r\end{array}
 \right]\in\R^{n_1\times r}.
\]
Introduce the notation
\[
 \bzeta_1 = \mV_r^\mT\bz_1, \quad \bzeta_2 = \mU_r^\mT\bz_2.
\]
where $\bz_1$ and $\bz_2$ are the signal-generating and clutter generating vectors, respectively, the signal and clutter parts can be written as
\begin{eqnarray*}
    \mA_1\bz_1 &=& \mX\mSigma \bzeta_1 \\
    \mA_2\bz_2 &=& \mX\mGamma \bzeta_2.
\end{eqnarray*}
This representation shows that the first columns of $\mX$ represent predominantly signal (large $s^2_j$) while the last columns represent predominantly clutter (large $c^2_j$).

\begin{figure}[ht!]
    \centerline{
\includegraphics[width=\textwidth]{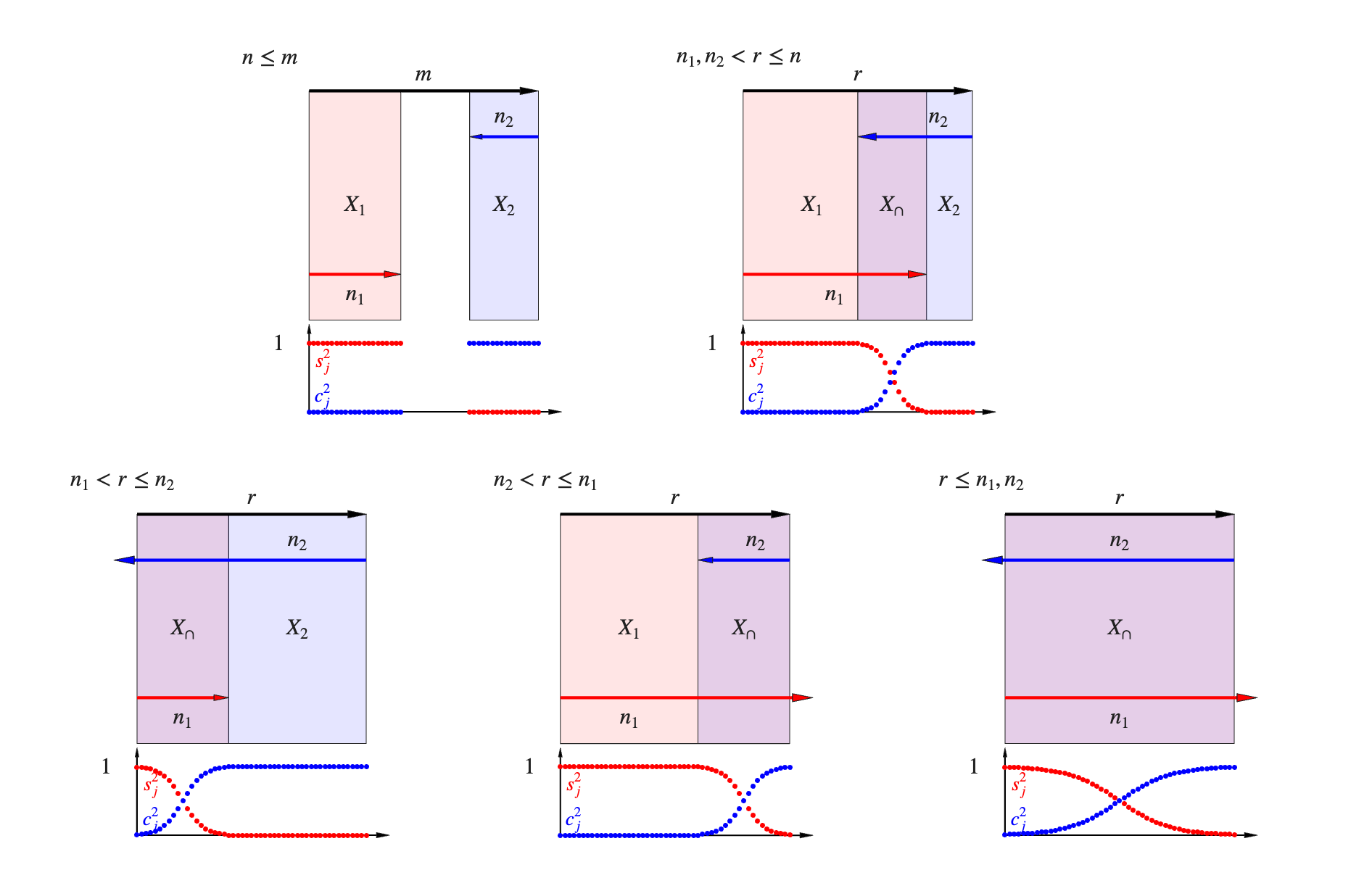}
    }
    \caption{Schematic representations of all possible partitionings of the matrix $\mX$ under different dimensional configurations. The red shading represents basis vectors contributing to the range of $\mA_1$, the blue shading corresponds to basis vectors contributing to the range of $A_2$. The purple shading corresponds to vectors in the intersection of the ranges. The weights $s_j^2$ and $c_j^2$ indicate the contribution of the $j$th column $\bx_j$  to the respective subspace, $s_j^2=1$ indicating the membership in the range of $\mA_1$ only and $c_j^2 = 1-s_j^2=1$ in the range of $\mA_2$ only. Observe that in the case when $n\leq m$, the GSVD separates the ranges cleanly.}\label{fig:partitionings}
\end{figure}

The matrix partitionings are schematically represented in Figure~\ref{fig:partitionings} in lexicographical order.

 \section{Spotlighting by oblique projections}\label{sec:oblique}
 
 Assume first, for simplicity, that the matrix $\mA$ has full column rank and that the ranges of $\mA_1$ and $\mA_2$ intersect trivially, 
 \[
 {\mathcal R}(\mA_1) \cap {\mathcal R}(\mA_2) = \{0\}.
 \]
 Since the columns of $\mA_1$ and $\mA_2$ span the range of $\mA$, it follows that the range of $\mA$ is the direct sum of the range of $\mA_1$ and the range of $\mA_2$,
 \[
  {\mathcal R}(\mA) = {\mathcal R}(\mA_1)\oplus {\mathcal R}(\mA_2),
  \]
  therefore every vector $\bb$ in ${\mathcal R}(\mA)$ can be written in a unique way as the sum of a vector $\bb_1$ in ${\mathcal R}(\mA_1)$ and a vector $\bb_2$ in ${\mathcal R}(\mA_2)$.  We remark that this unique representation follows from trivial intersection of the subspaces, which are not required to be mutually orthogonal.  
   Let $\mP_1$ denote the oblique projector $\mP_1:\R^m \to {\mathcal R}(\mA_1)$ along the space ${\mathcal R}(\mA_2)$, such that if $\mP_1 \bb = \bb_1$. 
 Applying the oblique projector $\mP_1$ to \ref{eq:model} and observing that $\mP_1 \mA_2= 0$ yields the oblique spotlight model 
  \begin{equation}
   \mP_1 \bb = \mA_1\bz_1 + \mP_1 \be.
  \end{equation}
Unlike in the original formulation, in the  spotlight with oblique projector the operator $\mA_1$ in the projected equation remains intact, and only the projection of the right hand side need be computed. However, while the oblique projector does not deteriorate the signal $\mA_1\bz_1$, the signal-to-noise ration may still deteriorate, as the norm of $\mP_1$ can be arbitrarily large depending on the angle between the subspaces, and therefore the noise component may be amplified.

The remainder of the section is devoted to understanding the properties and computational costs of spotlight with oblique projectors, starting from (\ref{GSVDT2})-(\ref{GSVDT1}). The discussion follows \cite{behrens1994signal}, see also \cite{ainsleigh1997observations} for similar applications. 

Consider the matrix $\mX\in\R^{m\times r}$ containing $r\leq m$ linearly independent vectors that span the (numerical) range of $\mA$ that is assumed to have rank $r$. 
We denote
\[
 {\mathcal W} = {\rm span}(\mX)\subset\R^m.
 \]
 Furthermore, assume that the columns of  $\mX$ are partitioned in two parts that we refer to as signal part, $\mX_s$, and clutter part, $\mX_c$. Without the loss of generality, we may assume that the columns are ordered so that
 \[
  \mX = \left[\begin{array}{cc}\mX_s & \mX_c\end{array}\right], \quad 
  \mX_s \in \R^{m\times k}, \quad\mX_c\in\R^{m\times(r-k)}.
 \]
 By the linear independence of the columns of $\mX$, we have
 \[
  {\mathcal W} = {\mathcal W}_s \oplus {\mathcal W}_c,
 \]
 where
 \[
 {\mathcal W}_s = {\rm span}(\mX_s), \quad
  {\mathcal W}_c = {\rm span}(\mX_c),
 \]
 the direct sum being an oblique one.
 We denote by $\mP\in\R^{m\times m}$ the orthogonal projector 
 \[
  \mP:\R^m\to{\mathcal W}, \quad\mP = \mX\underbrace{\big(\mX^\mT\mX\big)^{-1}\mX^\mT}_{=\mM},
 \]
 which is well-defined, since the columns of $\mX$ are linearly independent. Following \cite{behrens1994signal}, we write
 the projector as
 \[
 \mP = \left[\begin{array}{cc}\mX_s & \mX_c\end{array}\right]\mM = 
  \underbrace{\left[\begin{array}{cc}\mX_s & \mO_{m\times (r-k)}\end{array}\right]\mM}_{=\mP_s} +
   \underbrace{\left[\begin{array}{cc} \mO_{m\times k} & \mX_c\end{array}\right]\mM }_{=\mP_c} =\mP_s + \mP_c.
 \]
We observe that ${\mathcal R}(\mP_s) \subset {\mathcal W}_s$ and
${\mathcal R}(\mP_c) \subset {\mathcal W}_c$.  Therefore, given any $\bv\in{\mathcal W}$, we write it in components,
 \[
  \bv = \bv_s + \bv_c,
 \]
 and by the projection property of $\mP$, we have
 \[
 \bv_s + \bv_c = \mP \bv = \mP_s \bv + \mP_c \bv,
 \]
from which we deduce that
\[
  \mP_s\bv = \bv_s, \quad 
  \mP_c\bv = \bv_c.
\]
In particular, since the formulas above hold for any $\bv\in{\mathcal W}_s$ or
$\bv\in{\mathcal W}_c$, we have
\begin{equation}\label{range}
{\mathcal R}(\mP_s) = {\mathcal W}_s, \quad {\mathcal R}(\mP_c) = {\mathcal W}_c.
\end{equation}
Furthermore, by choosing $\bv \in {\mathcal W}_s$, we have $\bv = \bv_s$, implying that
\[
\bv_s = \mP\bv_s = \mP_s\bv_s + \mP_c\bv_c = \bv_s + \mP_c\bv_s,
\]
 that is,
 \[
 \mP_c\bv_s = 0.
 \]
Swapping the roles of the signal and the clutter, we arrive at the conclusion that
 \[
  {\mathcal W}_s\subset{\mathcal N}(\mP_c), \quad  {\mathcal W}_c\subset{\mathcal N}(\mP_s). 
 \]
 This observation implies that
 \[
  \mP_c\mP_s = \mP_s\mP_c = 0.
 \]
 Finally, using again the projection properties of $\mP$, we have
 \[
  \mP_s+\mP_c = \mP = \mP^2
  =(\mP_s+\mP_c)^2 = \mP_s^2 + \mP_c^2,
 \]
which implies that
\begin{equation}\label{proj}
    \mP_s^2=\mP_s,\quad \mP_c^2 = \mP_c.
\end{equation}
We therefore conclude that the operators $\mP_s$ and $\mP_c$ define (non-orthogonal) projectors onto the subspaces ${\mathcal W}_s$ and ${\mathcal W}_c$, respectively. Finally, consider the implementation of the projection. Given a vector $\bb\in\R^m$, we first solve $\bbeta\in\R^r$ that satisfies the equation
\begin{equation}\label{normal eqs}
 \big(\mX^\mT\mX\big)\bbeta = \mX^\mT \bb,
\end{equation}
which are the normal equations corresponding to the least squares problem
\[
 \bbeta = {\rm argmin}\|\mX\bbeta - \bb\|^2.
\]
Once we have the vector $\bbeta$, the projections are given by
\[
 \bb_s = \left[\begin{array}{cc}\mX_s & \mO_{m\times (r-k)}\end{array}\right]\bbeta, \quad  
  \bb_c = \left[\begin{array}{cc} \mO_{m\times k} & \mX_c\end{array}\right]\bbeta .
\]
These formulas highlight the computational challenge of working with the orthogonal projectors: in order to compute the projectors, one needs to solve the full normal equations (\ref{normal eqs}) that is a system of size $r\times r$. This computational task, if not organized properly, may be problematic from the point of view of the spotlighting idea where the goal is to reduce the computational complexity. In the following sections we present a few ideas for reducing the computational costs through randomized approximations.

 \section{Model reduction by priorsketching}\label{sec:model reduction}

 Sketching methods, or matrix compression by random embeddings, provide a powerful toolbox for speeding up numerical computations. In \cite{calvetti2026spotlight2}, it was pointed out that in the framework of Bayesian approximation error (BAE) analysis, random draws from the prior distribution of an unknown variable coincide formally with column sketching, providing an efficient way of estimating the essential range of the forward operator. Here, we develop this idea further, exploring how the 
 proposed  {\em priorsketching} can be leveraged to reduce the computational complexity of the range splitting by GSVD.

To summarize the idea of priorsketching, let $\bz_2^{(1)},\dots,\bz_2^{(\ell)}$ be independent draws from the prior of the nuisance vectors, with prior covariance $\mGamma_2$. We assume a zero prior mean, otherwise $\bb$ can be replaced by $\bb-\mA_2\bar \bz_2$ and the draws are centered. The samples can be used to form the sketching matrix,
\begin{equation}\label{eq:priorsketch}
\mOmega=\ell^{-1/2}\left[\begin{array}{ccc} 
 \bz^{(1)} & \cdots & \bz^{(\ell)}
 \end{array}\right] \in\mathbb R^{n_2\times\ell},
  \qquad \mathbb{E} \left[\mOmega\mOmega^\mT\right]=\Gamma_2 .
\end{equation}
The matrix $\mA_2\mOmega$ has two different interpretations. Statistically, the columns of  $\mA_2\mOmega$ are samples of the measurements corresponding to the nuisance parameters. Moreover,  $\mA_2\mOmega\mOmega^{\mT}\mA_2^{\mT}$ is a Monte Carlo estimate of the covariance that in the BAE paradigm is added to the noise model, $\mA_2\mGamma_2\mA_2^{\mT}$. From a numerical linear algebra perspective, however, $\mA_2\mOmega$ is a right sketch of $\mA_2$ with test matrix $\mOmega$, or a range finder. More specifically, for (non-white) Gaussian samples, $\mOmega=\mGamma_2^{1/2}\mG$ where $\mG$ is a 
standard Gaussian sketch, so $\mathcal{R}(\mA_2\mOmega)$ is a randomized range finder
for $\mA_2\mGamma_2^{1/2}$. If the target rank is $k$ and we have some small oversampling $p\ge2$, $\ell=k+p$,
\begin{equation}\label{eq:hmt}
  \mathbb{E} \left\|(\mI-\mP_{\mathcal {R}(\mA_2 \mOmega)} )\mA_2\mGamma_2^{1/2}\right\|_F^2
  \le\left(1+\frac{k}{p-1}\right)\sum_{j>k}\sigma_j\left(\mA_2\mGamma_2^{1/2}\right)^2,
\end{equation}
where the functions $\sigma_j(\,\cdot\,)$ denote the singular values and $\mP_{\mathcal {R}(\mA_2 \mOmega)}$ is the orthogonal projector onto $\mathcal {R}(\mA_2 \mOmega)$~\cite{halko2011}. With noise $\be\sim N(0,\eta^2\mI)$, only
the directions with $\sigma_j(\mA_2\mGamma_2^{1/2})>\eta$ can be told apart from the noise.

Their span is the essential range of the nuisance, and from~\eqref{eq:hmt} it follows that a number of prior draws slightly larger than its dimension suffices to capture it, independently of the rank of $\mA_2$. For smooth priors these singular values decay fast, so the essential range is small. Note that Gaussian sketches are the special case of $\mGamma_2 = \mI$. 

To investigate the viability of the priorsketching, and its capability to approximate the range of the clutter part, we consider a reduced model for \eqref{eq:model} written as
\begin{equation}\label{eq:reducedmodel}
 \bb = \mA_1 \bz_1 + \mA_2 \mOmega \by_2 + \be, \quad \bz_ 2 = \mOmega \by_2,
 \end{equation}
and replace the original inverse problem by the reduced problem of estimating the pair $(\bz_1,\by_2)$. We consider two cases. 

\paragraph{Case 1: the reduced problem is over-determined.}
In this case we can think about the GSVD subspace splitting with $\mA_2$ replaced by $\mA_2\mOmega$. This reduces the computational costs since the GSVD is now performed on an $m\times(n_1+\ell)$ instead of an $m\times(n_1+n_2)$ matrix. In this case only the range of $\mA_2\mOmega$ matters, so the quality of the reconstruction $\bx_1$ will depend on the quality of the range finder.  By~\eqref{eq:hmt}, a modest number of prior draws spans the nuisance signal up to the noise level. A standard Gaussian sketch has rough draws whose images spread over many directions, and it needs many more columns to explain the same signal. In the numerical examples in section \ref{sec:examples}, we show that with the same number of samples (i.e. sketch dimension), the prior sketch explains a much larger part of the clutter contribution to the measurements than the standard Gaussian sketch.
\paragraph{Case 2: the reduced problem is under-determined.} In this case, $\bx_1$ is not uniquely  determined after the projection, because $n_1+\ell\ge m$, because $\mA_1$ is itself rank deficient or ill-conditioned.  From the non-uniqueness of the solution of the reduced linear system \eqref{eq:reducedmodel}, the prior on $\bx_2$ directly influences how each direction of the measurements is explained through the region of interest or the nuisance. In this case, we conjecture that using prior samples one can reach the accuracy of the unsketched model with fewer
samples than using a standard Gaussian sketch. However, once the sketched covariance covers the clutter signal, its precise form has little influence on $\bx_1$. In this regime, the prior and white covariances give the same reconstruction, at the level obtained when the clutter is known. However, a clever use of the GSVD can become crucial to correctly regularize the obtained solution.  This claim is supported by the experiments. Finally, note that even if we are in the under-determined case, we can still have a big  null space: so some of the results of Case 1 might apply when the rank of $\mA_2$ is smaller than $n_2$.



\paragraph{GSVD and priorsketching}\label{sec:GSVD and prior}

As in the previous section, we model the unknown of interest $\bx\in\R^n$ as a $\R^n$-valued random variable $\bX$ having a prior density $\pi_\bX$. We can then generate a sample $\{\bx^{(1)}, \ldots, \bx^{(\ell)}\}$ by random draws from the prior density, and define the sketching matrix
\[
 \Omega = \left[\begin{array}{ccc} 
 \bx^{(1)} & \cdots & \bx^{(\ell)}
 \end{array}\right] \in\R^{n\times\ell}.
\]
To reduce the dimensionality, we approximate the by the sketched matrix, partitioning it according to the spotlight scheme,
\begin{equation}\label{sketched matrices}
 \mA \Omega = \left[\begin{array}{cc}\mA_1 & \mA_2\end{array}\right]\left[\begin{array}{c} \Omega_1 \\ \Omega_2\end{array}\right] = \mA_1\Omega_1 + \mA_2\Omega_2 = \widetilde\mA_1 + \widetilde\mA_2.
\end{equation}
We then compute the GSVD of the sketched matrices,
\begin{eqnarray*}
\widetilde \mA_2 &=& \mX \mC^\mT \mU^\mT \\
\widetilde \mA_1 &=& \mX \mS^\mT \mV^\mT,
\end{eqnarray*}
yielding an approximate basis $\mX$ for the ranges. 
In particular, choosing the sample size such that $2\ell<m$,
The GSVD problem reduces to the Case I, the genuinely overdetermined case, i.e., 
\[
 \mX = \left[\begin{array}{cc} \mX_1 & \mX_2 \end{array}\right] \in\R^{m\times 2\ell}, \quad \mX_\cap = \emptyset,
\]
where $\mX_j \in\R^{m\times \ell}$, and there is no overlap.
Hence, $\mX_1$ represents purely the range of $\widetilde\mA_1$ and $\mX_2$ that of $\widetilde \mA_2$.
To solve the oblique projector, we need to solve only a system of $2\ell\times 2\ell$, which is relatively inexpensive if the sample size is kept small. The trade-off therefore is between the quality of the approximation of $\mA$ by the matrix $\mA\Omega$, which calls for larger $\ell$, and the computational cost of the GSVD and the oblique projectors. 


 \section{Computed examples}\label{sec:examples}

 In this section, the ideas presented in the paper are elucidated by computed examples. The first example is a one-dimensional proof of concept, followed by two realistic problems, X-ray tomography and high definition electroencephalography (HD-EEG).

 \subsection{ One-dimensional deconvolution } 
\begin{figure}[ht!]
    \centerline{  \includegraphics[width=0.85\textwidth]{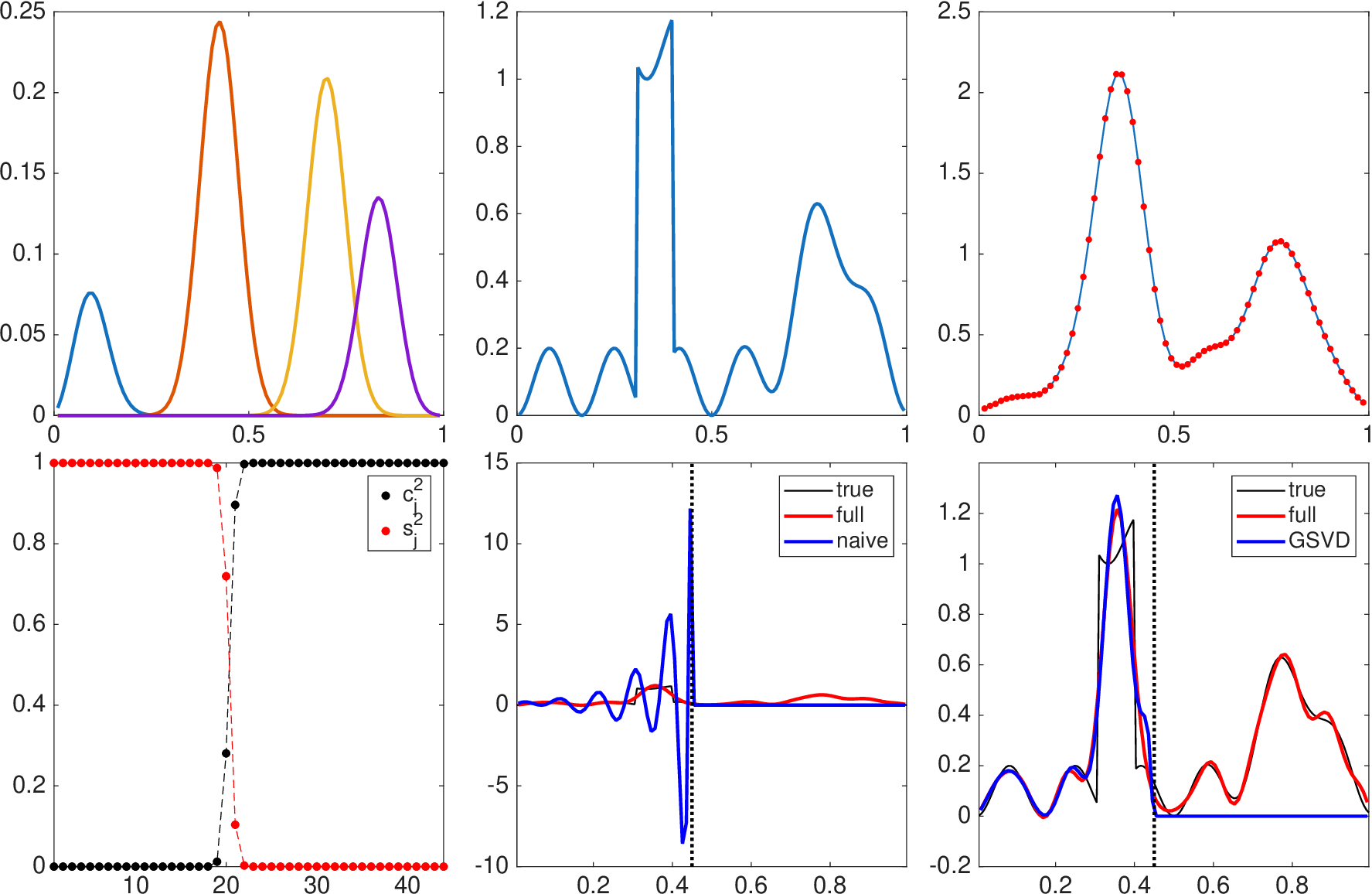}
    }
    \caption{First row: Some kernel functions $t\mapsto K(s_j,t)$ with four different values of $s_j$ (left). The generative model $f_0(t)$ (middle). The noiseless signal plotted as a solid line, the red dots showing the low noise data (right). \\
    Second row: The weights $s_j^2$ and $c_j^2$ for $1\leq j\leq k = 45$ (left). The na\"{i}ve reconstruction (blue curve) obtained by ignoring the clutter term and using the same Tikhonov regularization parameter as in the solution of the full model (red curve) (middle). Spotlight reconstruction after oblique projection of the data to ${\rm span}\{\bx_1,\ldots,\bx_{k'}\}$ with the cut-off index $k' =26$ (blue curve),setting $z_j=0$ for $j>k'$. The Tikhonov regularization parameter $\alpha$ is the same as with the full model reconstruction, plotted in red (right).
   }\label{fig:one D}
\end{figure}

 We start with a simple proof of concept example with low-dimensional matrices. The inverse problem is to estimate a function $f:[0,1]\to\R$ from noisy discrete observations of the function
\[
 g(s) = \int_0^1 K(s,t) f(t) dt,
\]
where the kernel $K$ is given by the formula
\[
 K(s,t) = t(1-t) e^{-\kappa(t-s)^2},
\]
the width parameter being $\kappa = 200$. We discretize the problem by a collocation method, writing
\begin{equation}\label{deconv}
 b_j = \Delta t\sum_{\ell=1}^n K(s_j,t_\ell)f(t_\ell) + \varepsilon_j,
\end{equation}
where $\Delta t = 1/n$ and the collocation points are chosen as
\[
 t_\ell = \frac \ell{n+1},\quad 1\leq\ell\leq n, \quad s_j = \frac{j}{m+1}, \quad 1\leq j\leq m,
\]
setting $n = 100$ and $m=70$. We generate the data using a function $f_0(t)$, and to avoid the ``inverse crime", the data is computed using a denser grid with $n_0 = 160$ discretization points. Finally, scaled Gaussian whilte noise with standard deviation $\sigma = 10^{-3}$ is added to the noiseless signal. In Figure~\ref{fig:one D}, the first row from left to right shows some of the kernel functions $t\mapsto K(s_j,t)$ with four different choices of $s_j$, the generative function $f_0$, and the noiseless data.

We define $z_j = f(t_j)$, $\mA = [\Delta t K(s_j,t_\ell)]\in\R^{m\times n}$ and for reference, solve the inverse problem using standard Tikhonov regularization, 
\[
 \bz_\alpha = {\rm argmin}\{\|\mA \bz - \bb\|^2 + \alpha \|\bz\|^2\},
\]
choosing the regularization parameter $\alpha = 10^{-4}$, which gives a good match with the generative model, as shown in 
the rightmost panel of the second row of Figure~\ref{fig:one D}.

To test the spotlight inversion by GSVD, we  partition the vector into signal and clutter part,
\[
 \bz = \left[\begin{array}{c} 
     \bz_1 \\ \bz_2
 \end{array}\right], \quad
  \bz_1 = \left[\begin{array}{c} 
     z_1 \\ \vdots \\z_k
 \end{array}\right], \quad 
   \bz_2 = \left[\begin{array}{c} 
     z_{k+1} \\ \vdots \\z_n
 \end{array}\right],
\]
where $k = 45$, and the matrix $\mA$ accordingly. We then compute the GSVD corresponding to this partitioning. In Figure~\ref{fig:one D}, the leftmost panel in the second row shows the weights $s_j^2$ and $c_j^2$. The weights $s_j^2$  are equal to one up to four decimals for $j\leq 18$, and equal to zero for $j\geq 23$. We compute the oblique projection of the data $\bb$ on ${\rm span}\{\bx_1,\ldots,\bx_{k'}\}$, $\bb_1 = \mP\bb$,  and solve the reduced spotlight problem using Tikhonov regularization,
\[
 \bz_{1,\alpha} = {\rm argmin}\{\|\mA_1 \bz_1 - \bb_1\|^2 + \alpha \|\bz_1\|^2\},
\]
with the same value for the regularization parameter as for the non-reduced problem. The numerical test show that for $k'\geq 26$, the reconstruction shows no boundary artifact as shown in Figure~\ref{fig:one D}, while for smaller values of $k'$, the spotlight solution has a boundary artifact that grows significantly as $k'$ decreases. This simple example suggests that it is advisable to include slightly more basis vectors in the matrix $\mX_1$ than what the weights $s_j^2$ indicate. 

To test the effect of prior sketching, we replace the clutter reconstruction by
$\bz_2=\mOmega\by_2$ following \eqref{eq:reducedmodel}. In particular, we compare two different $\mOmega\in\R^{(n-k)\times\ell}$: a white Gaussian sketch and a priorsketch. For the first, the entries of $\mOmega$ are independent standard Gaussians, while for the latter, the columns of $\mOmega$ are draws from a Gaussian prior with constant mean $\mu=0.25$ and a Mat\'ern-$5/2$
covariance 
with standard deviation $\tau=0.25$ and length scale $\rho=0.15$. Each draw is computed as $\mu+\mL\bw$, where $\bw\in\R^n$ is standard normal and $\mL$ is the Cholesky factor of $\mGamma$. Note that we only use the last $n-k$ entries, corresponding to the clutter. 

For the reduced problem we use the same spotlight procedure, with $\mA_2$ replaced by
$\mA_2\mOmega$: we compute the GSVD of $(\mA_1^\mT,(\mA_2\mOmega)^\mT)$, project $\bb$
obliquely along the first $k'$ directions $\bx_1,\dots,\bx_{k'}$ (ordered by decreasing
clutter weight $s_j^2$), and apply Tikhonov regularization with the same $\alpha$.
Unlike in the full model, the cut-off needs no tuning for choosing $k'$: Since $\mA_2\mOmega$ has only $\ell$
columns, the weights split sharply into $s_j^2\approx1$ for $\ell$ directions and
$s_j^2\approx0$ for the rest, and we take $k'=\#\{j:\ s_j^2>10^{-4}\}$, which gives $k'=\ell$.

\begin{figure}[h!]
    \centerline{ \includegraphics[width=0.45\textwidth]{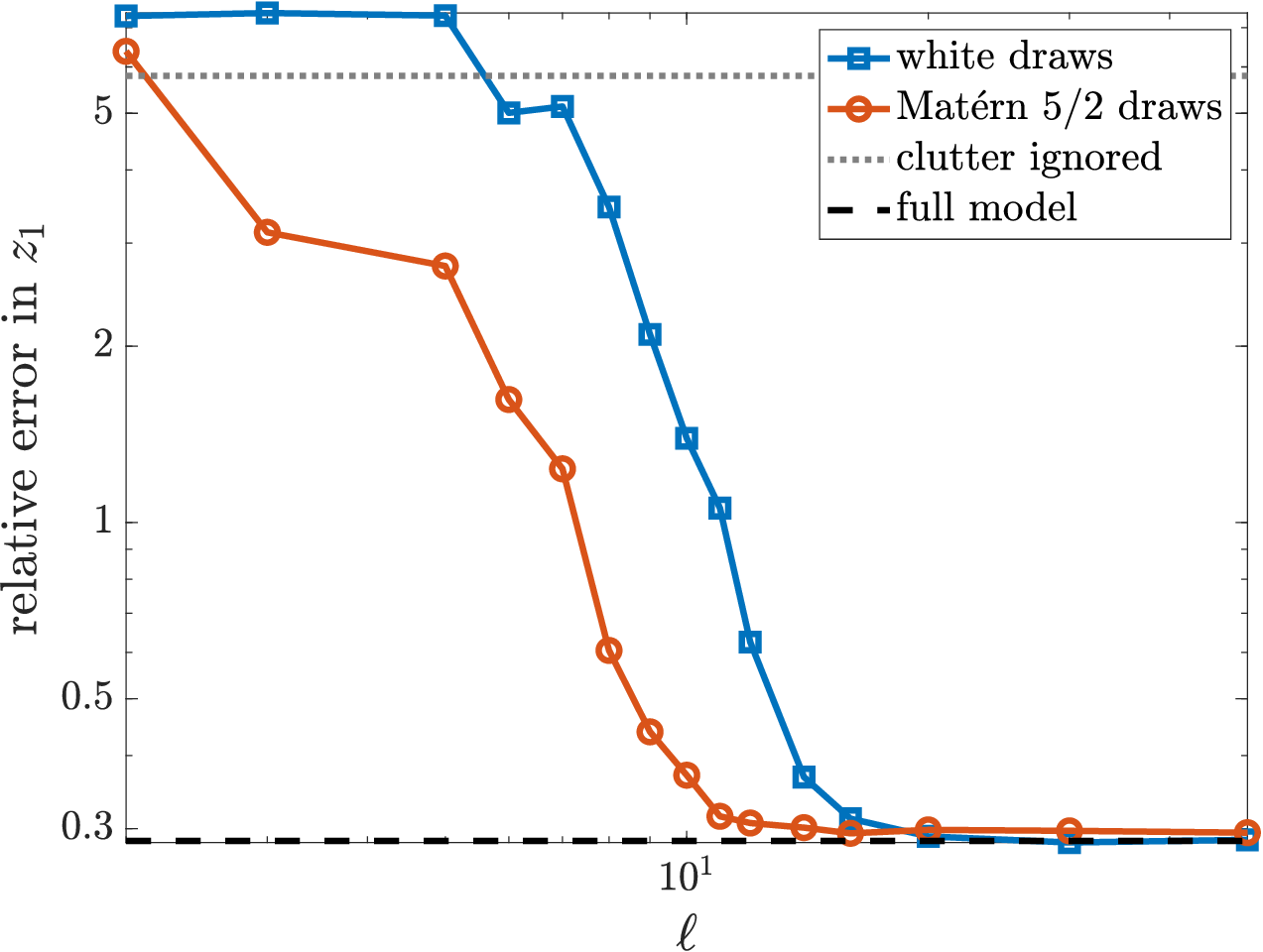}
   }
    \caption{Relative errors corresponding to different models of the clutter as a function of the sketch size. 
    }\label{fig:ex2_error_l}
\end{figure}

Figure~\ref{fig:ex2_error_l} shows the median relative error $\|\bz_{1,\alpha}-\bz^{\rm true}_1\|/\|\bz^{\rm true}_1\|$ over $50$ independent sketches
for $\ell$ between $2$ and $50$. Note that the generative function used for the data is not the same as the true solutions (since we are not committing the inverse crime). The references are the naive reconstruction that ignores the clutter and the restriction to the region of interest of the full-model solution $\bz_\alpha$. Both sketches reach the full-model error, as we had predicted, but the prior sketch needs fewer samples. 


\subsection{Computed local tomography}

\begin{figure}[h!]
    \centerline{
   \includegraphics[width=0.7\textwidth]{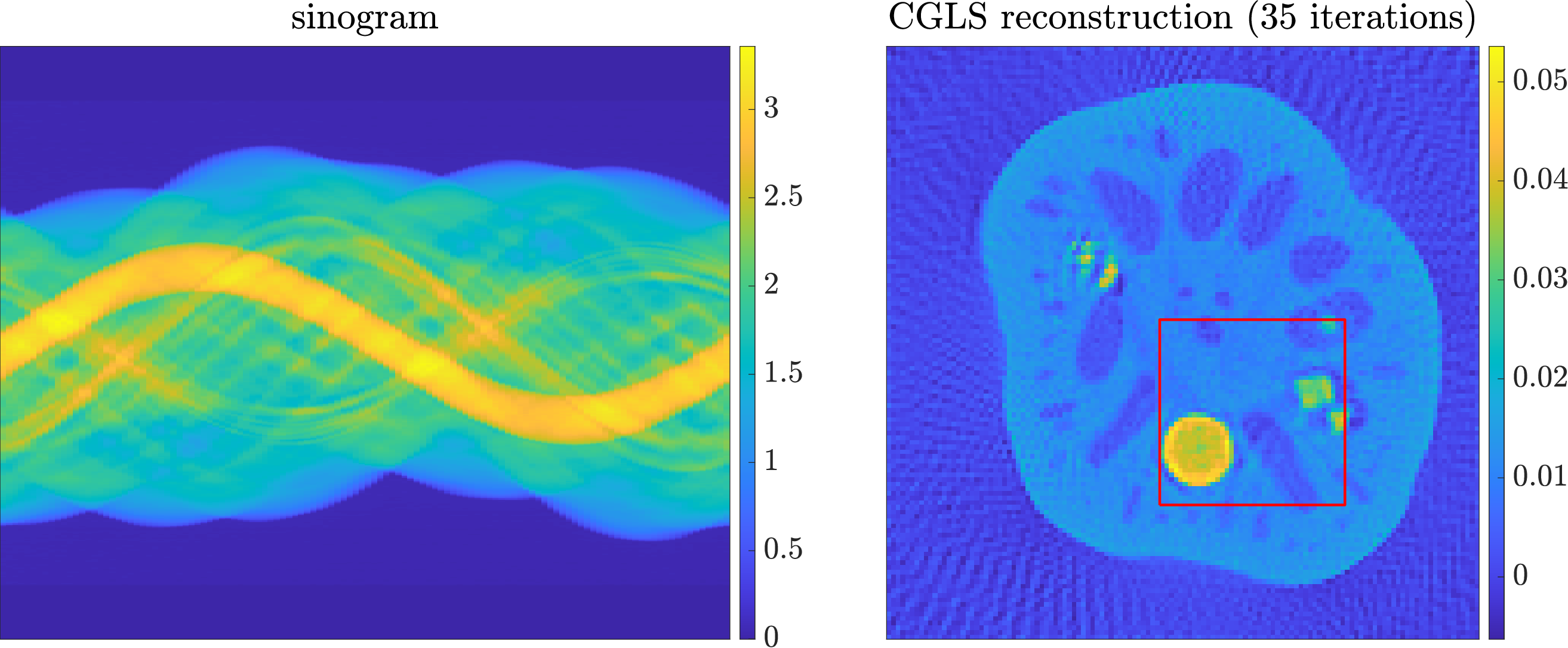}
   }
    \caption{The sinogram data, as well as the full reconstructed image computed by using a standard LSQR algorithm with early stopping triggered by the discrepancy principle with tolerance 1.1, indicating also the region of interest.}\label{fig:full tomo}
\end{figure}

For the more realistic problem, and to demonstrate the role of priorconditioning, we revisit the local tomography problem discussed in \cite{Calvetti2026spotlight1,calvetti2026spotlight2}. The data and the forward model are given in the open access data file {\tt LotusData128.mat}, downloaded from the website
{\tt https://fips.fi/category/open-datasets/}, the X-ray tomography data of a lotus root,
see \cite{bubba2016tomographic} for description.
The data vector $\bb\in\R^m$ is the vectorized sinogram matrix, $\bb = {\rm vec}(\mB)$, $\mB \in\R^{429\times 200}$,
and the forward operator matrix maps the image discretized in $128\times 128$ pixels to the sinogram, hence, $(m,n) = (85\,800,16\,384)$. From the discretized image, we select a $40\times 40$ window as our ROI. The sinogram data, as well as the full reconstructed image computed by using a standard CGLS algorithm with early stopping criterion, indicating also the region of interest, are shown in Figure~\ref{fig:full tomo}. To stop early we use the discrepancy principle with tolerance 1.1 times the estimated standard deviation of the noise level, which is estimated by looking at an `empty' region of the sinogram, where the entries of $\bb$ contain only noise, and computing the standard deviation of the pixels in that region. In particular, we take rows $50$ to $55$ of $\mB$.

To reconstruct the absorption coefficient image in the ROI, we first reduce the dimension of the data, discarding all data components the correspond to X-rays that do not intersect with the ROI, as they carry no information about the image in the spotlight region. After this reduction, the forward matrix $\mA$ is of size $(m',n) = (51\,480,16\,384)$.

\begin{figure}[h!]
    \centerline{
   \includegraphics[width=0.9\textwidth]{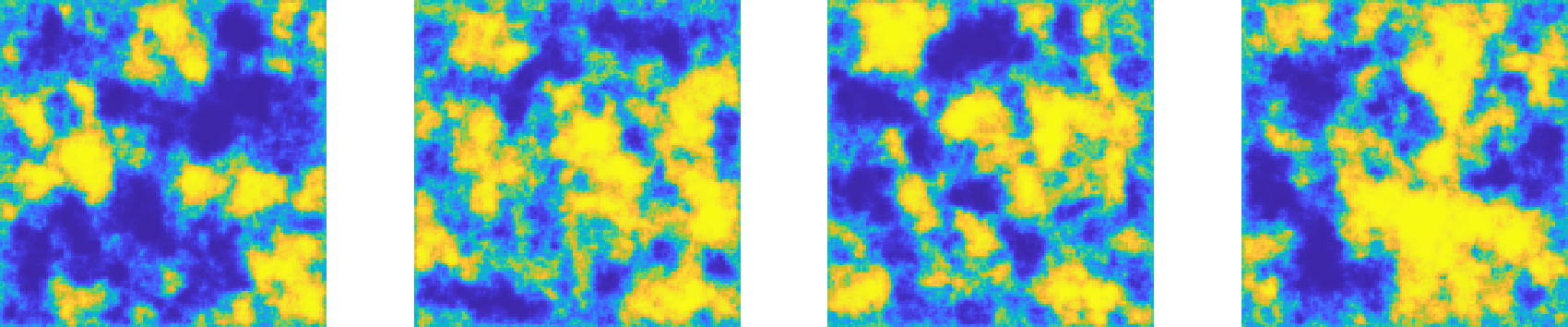}
   }
    \caption{Four random draws from the model (\ref{tomo prior}). The scale parameter is $\gamma = 0.1$, the length parameter is $\lambda = 10$ in pixel units, and the contrast parameter is $\beta = 1$. The images are $128\times 128$ pixels, and the color scale ranges from 0 (dark blue) to $\gamma = 0.1$ (light yellow).}\label{fig:draws}
\end{figure}

To demonstrate effect of the priorsketching, we define a prior model as follows. Let $\Xi$ denote a random variable of Whittle-Mat\'{e}rn type, satisfying the discretized stochastic PDE,
\[
 (-\mL + \lambda^{-2}\mI)\Xi = W, 
\]
where $\mL$ is the discretized Dirichlet Laplacian over the image area, and $W$ is the standard normal Gaussian random variable with independent components, and $\lambda>0$ is the correlation length. The random variable $X$ representing the prior of the image is given by
\begin{equation}\label{tomo prior}
 X = \frac{\gamma}{1 + {\rm exp}(-\beta\,\Xi)},
\end{equation}
understood component-wise, where $\gamma$ is a scale parameter, adjusting the dynamical range of the random variable to correspond to the a priori expectation of the image scale, and $\beta$ is a contrast parameter. In Figure~\ref{fig:draws}, we show some random draws from this prior.

\begin{figure}[h!]
    \centerline{
   \includegraphics[width=0.9\textwidth]{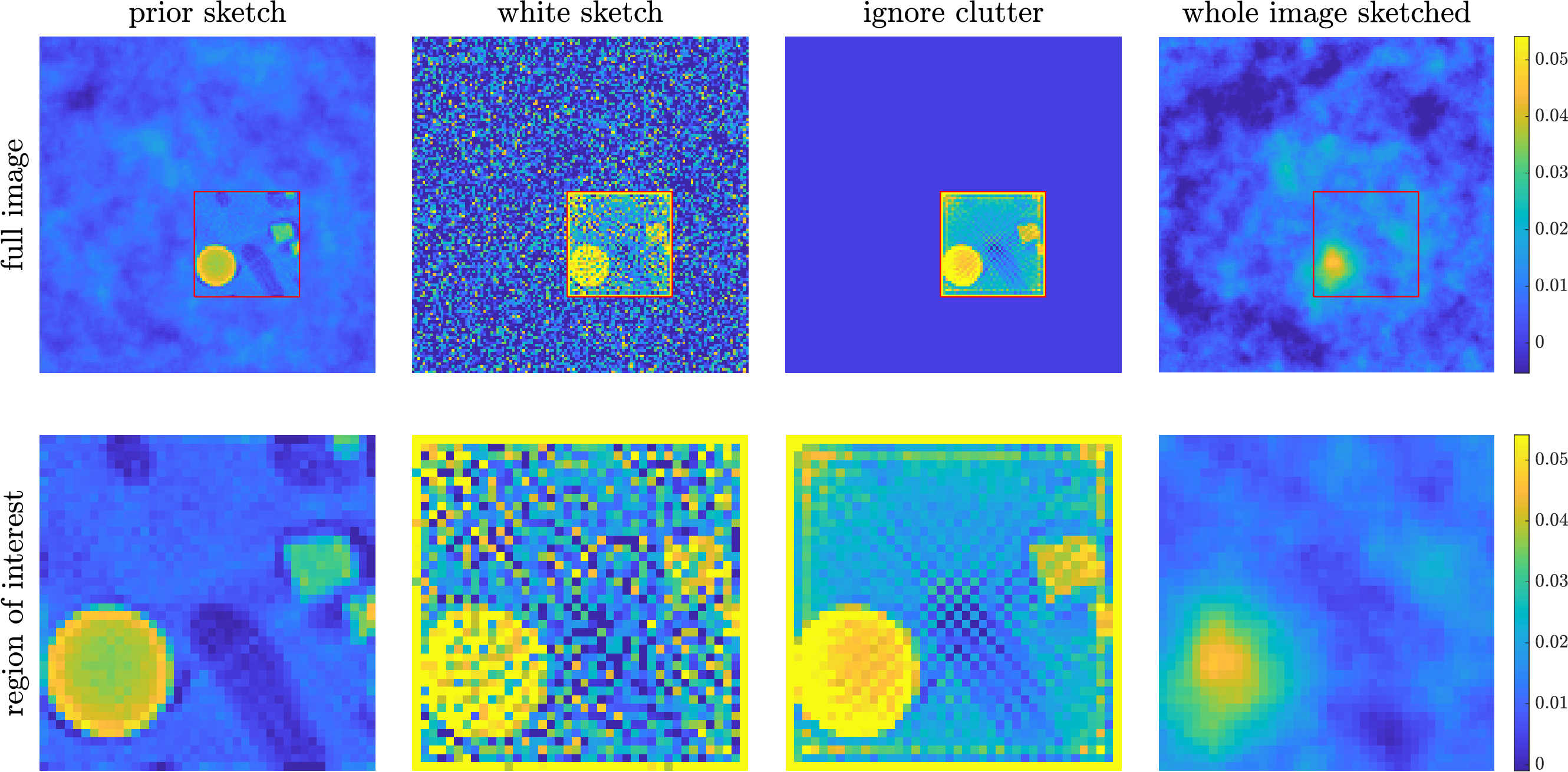}
   }
    \caption{Reconstructions using sketching on the nuisance parameters for different sketching matrices.}\label{fig:ex1_recon}
\end{figure}

To demonstrate the power of priorsketching, we start by considering the idea of reducing the dimensionality of the clutter parameter, as outlined in section~\ref{sec:model reduction}. Figure~\ref{fig:ex1_recon} shows the reconstructions (both for the full image and a zoom-in on the ROI) for different choices of the sketch matrix. In particular, we solve \eqref{eq:reducedmodel} for $\Omega$ being $\bf0$, a priorsketch and a (scaled) white Gaussian sketch. For comparison, we also provide the solution where both $\mA_1$ and $\mA_2$ are sketched. The size of the each sketch is 100 in all the cases, and the parameters for the prior model in \eqref{tomo prior} are chosen as indicated in the caption of Figure~\ref{fig:draws}.

\begin{figure}[h!]
    \centerline{
   \includegraphics[width=0.45\textwidth]{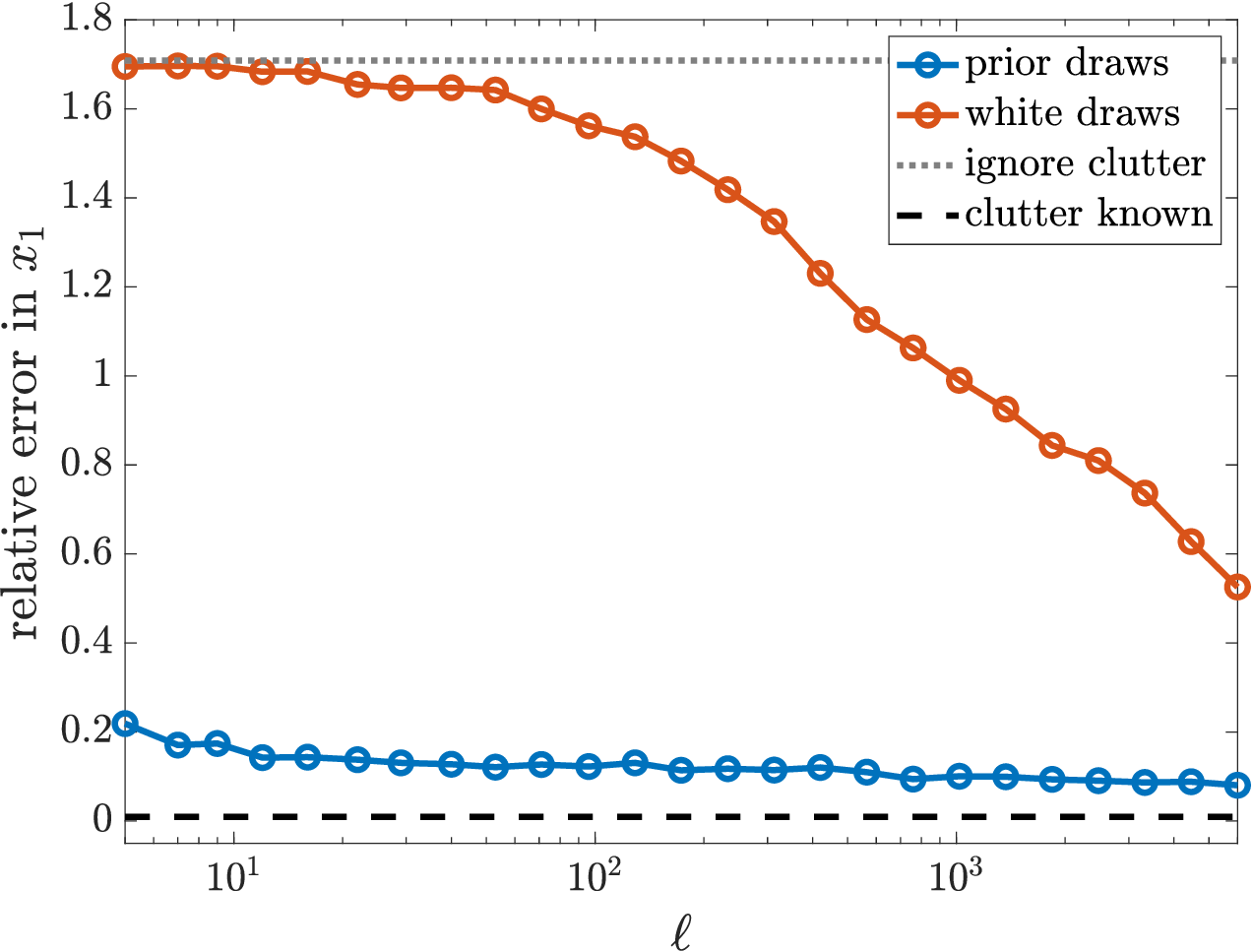}
   }
    \caption{Relative errors corresponding to different models of the clutter. The reference solution is the full sinogram solution of Figure~\ref{fig:full tomo} restricted to the ROI, $\bz_{\rm ref}$, and the relative error is $\|\bz_{\rm model} - \bz_{\rm ref}\|/\|\bz_{\rm ref}\|$, where $\bz_{\rm model}$ is the solution corresponding to the clutter models. The model ``ignore clutter" simply approximates $\bz_2 = 0$, while the models ``prior draws" and ``white draws" use the reduced models (\ref{eq:reducedmodel}) with either the white noise sketch or the prior sketch.
    }\label{fig:ex1_error_l}
\end{figure}

In Figure~\ref{fig:ex1_error_l}, we show the dependency of the relative error norm on the ROI and the sketch size. For reference, in dotted lines, we show the relative error norm in $\bz_1$ obtained by solving the full problem including the clutter part $\bz_2$ as well as the ROI problem ignoring the clutter. As expected, sketching the clutter sits comfortably in between the extreme cases when the clutter is known and when it is ignored, with prior samples given much more relevant information early on, as discussed in Case 1 of section~\ref{sec:model reduction}.

\begin{figure}[ht!]
    \centerline{
   \includegraphics[width=0.9\textwidth]{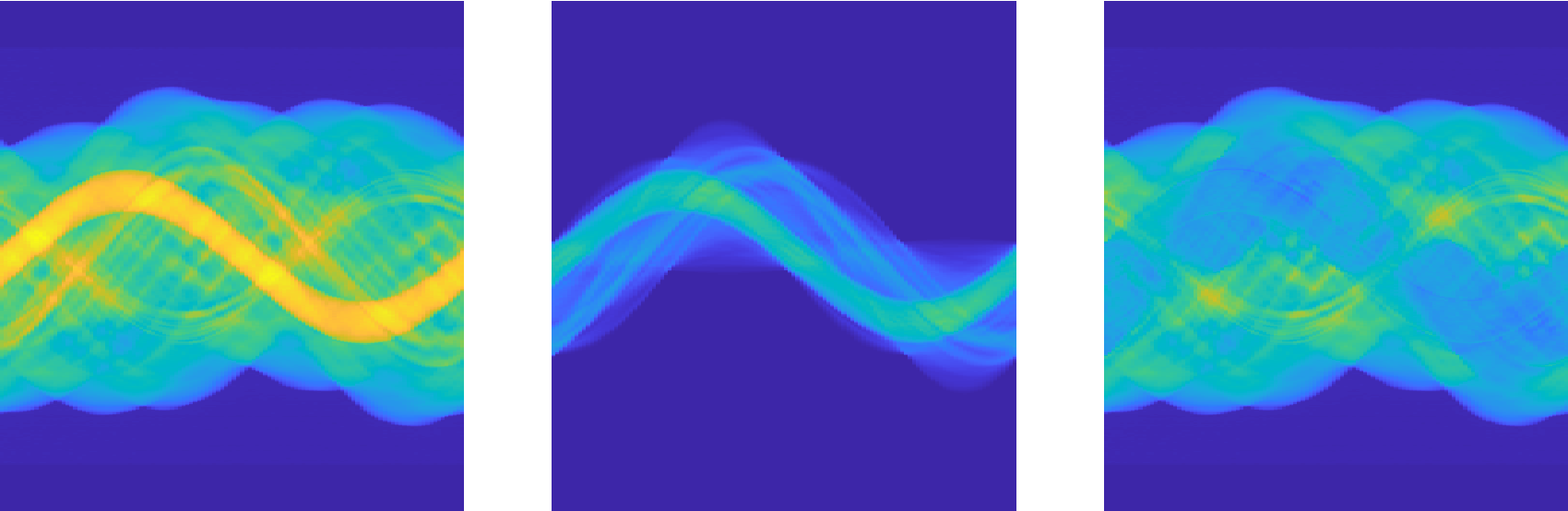}
   }
    \caption{Signal separation of the tomography problem by GSVD: Full sinogram data (left), tomography data projected obliquely onto the subspace spanned by columns of $\mX_1$ (center), and the remainder (right).}\label{fig:tot signal separation}
\end{figure}

\begin{figure}
    \centerline{
   \includegraphics[width=0.9\textwidth]{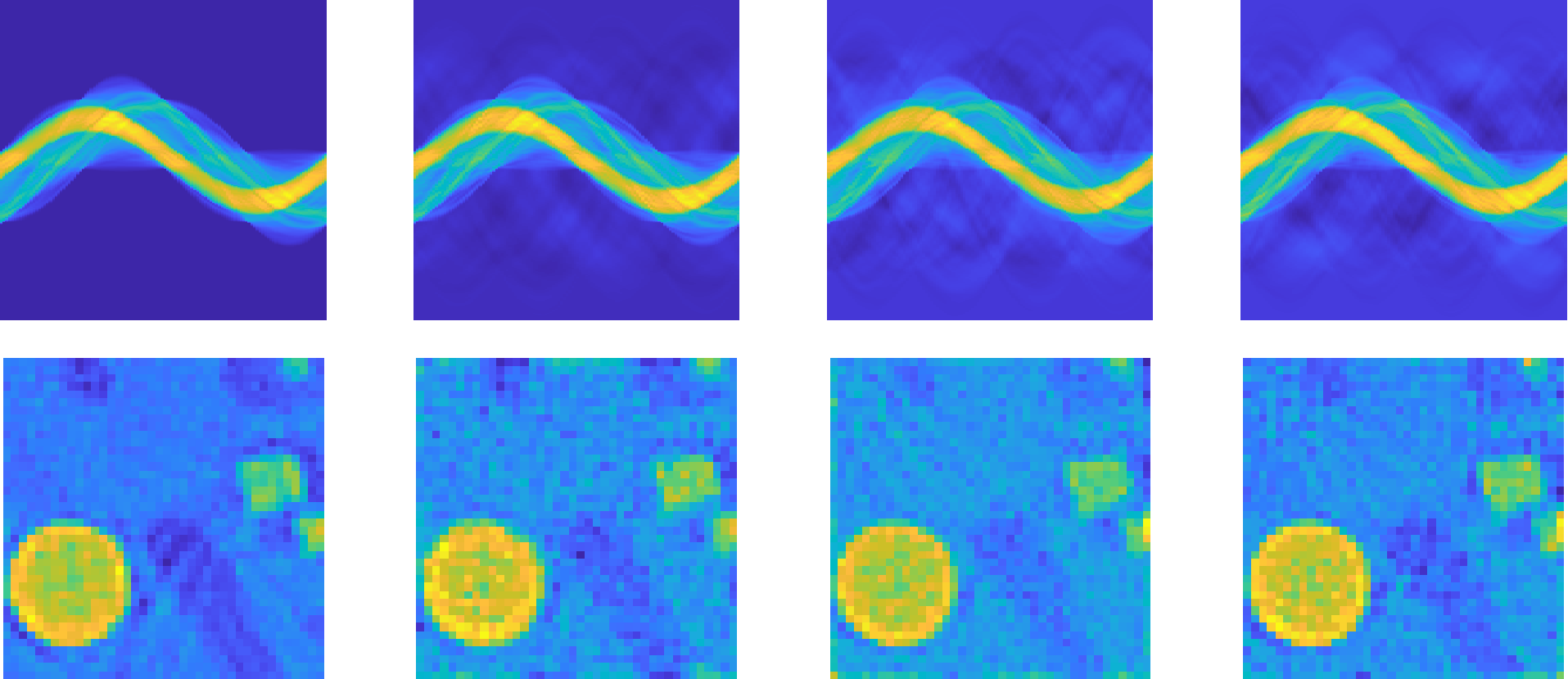}
   }
    \caption{Signal separation and reconstructions based on GSVD. The upper row shos the projected sinograms, and the lowe row the corresponding reconstructions of the ROI by solving the least squares problem of the reduced model. The first column corresponds to GSVD of the matrices without priorsketching (the sinogram is the same as in Figure~\ref{fig:tot signal separation} with a different scaling of the color scale), the following columns from left to right corresponding to priorsketching with sample size 500, 1\,000 and 1\,500, respectively. The computation times of the GSVDs with the three sample sizes are 4.8, 18.4, and 41.8 seconds, respectively.}\label{fig:GSVD tomo}
\end{figure}

Finally, we consider the idea of using the priorsketching to reduce the complexity of the GSVD computation, as discussed in section~\ref{sec:GSVD and prior}. As a first test, we compute directly the GSVD of the pair $(\mA_2^\mT,\mA_1^\mT)$ without priorsketching. Due to the sizes of the matrices, the process is slow, requiring on a standard MacBookPro (Apple M4 processor, 16GB) running Matlab built-in GSVD algorithm about 22 minutes and 20 seconds. The resulting basis vector matrix $X$ has 16\,384 columns, and the weights $s_j^2$ are neatly identifying the spanning vectors, $s_j^2 = 1$ for $1\leq j\leq 1\,600$ while $s_j^2 = 0$ for $j>1\,600$. We compute the oblique projections, solving first in the least squares sense the problem $\mX\bbeta = \bb$ for $\bbeta$ by using the LSQR algorithm of Matlab, and setting
\[
 \bb_1 = \left[\begin{array}{cc} \mX_1 & 0\end{array}\right]\bbeta, \quad \bb_2 = \bb - \bb_1.
\]
The three vectors $\bb$, $\bb_1$ and $\bb_2$ are shown as sinograms in Figure~\ref{fig:tot signal separation}.
The least squares solution of the obliquely projected reduced problem $\mA_1\bz_1 = \bb_1$ is shown in Figure~\ref{fig:GSVD tomo}.

For comparison, we perform the signal separation using the priorsketching of the matrix $\mA$. Using the prior model  (\ref{tomo prior}), we generate first a samples of $\ell = 500, 1\,000$ and $1\,500$ independent draws, and compute the corresponding sketched matrices $\widetilde\mA_1$ and $\widetilde\mA_2$ defined in (\ref{sketched matrices}), and consequently, compute the obliquely projected data $\bb_1$ based on the matrix $\mX$. in this case, the matrix is of size $m\times 2\ell$, and the corresponding coefficients $s_j^2$ show that the $\ell$ first columns correspond to the approximate signal space, and the $\ell$ last ones to the clutter space. For comparison, the computation of the GSVD with the same equipment as before takes 4.8 seconds with $\ell =500$,  18.4 seconds with $\ell = 1\,000$, and  41.8 seconds with $\ell = 1\,500$, the latter being roughly 3\% of the time without priorsketching. The decomposition of the sinogram data into the obliquely projected parts, as well as the reconstructios of the ROI by solving the reduced least squares problem $\mA_1 \bz_1 = \bb_1$ with projected data
are shown in Figure~\ref{fig:GSVD tomo}.

 \subsection{EEG signal separation}

In this example, we consider the GSVD based signal separation in the context of high definition electroencephalography (HD-EEG). In EEG, the goal is to extract information of the electrical brain activity based on surface voltage measurements on the head. We denote by $v_k$ the voltage at the $k$th surface electrode, $1\leq k\leq m$. To model the electrical activity, the cortical region of the brain is discretized by choosing $n$ dipole locations, defining the source space $S =\{\br_j\}_{j=1}^n$ , and positioning dipoles of dipole moments $\bq_j\in\R^3$ at the source space locations. Assuming that the geometry and the conductivity structure of the head is known, the linearity of Maxwell's equations allows us to write the current-to-voltage map under the source dipole approximation as
\[
 \bv =\left[\begin{array}{c} v_1\\ \vdots \\v_m\end{array}\right] = \sum_{j=1}^n \mL_j \bq_j, 
\]
where the matrices $\mL_j\in\R^{m\times 3}$ represent the computed voltage responses of each dipole. By stacking the dipole vectors into a source vector $\bq$ and merging the single dipole matrices into a lead field matrix $\mL$, we get the linear model
\[
 \bb = \mA \bx + \be, \quad \mA =\left[\begin{array}{ccc} \mL_1 & \cdots &\mL_n\end{array}\right]\in\R^{m\times 3n}, \quad \bx = \left[\begin{array}{c}\bq_1 \\ \vdots \\\bq_n\end{array}\right] \in\R^{3n}.
\]
In this example, we assume that the source and the voltage vectors are time dependent, $\bx = \bx(t)$, and $\bb =\bb(t)$, and we observation is corrupted by additive noise $\be = \be(t)$.

The inverse problem of EEG is to estimate the source current distribution in the brain from the voltage measurements. Due to the central role of EEG in, e.g., epilepsy treatment and various cognitive studies, the inverse problem is a widely studied topic not discussed in more detail here, see, e.g., \cite{grech2008review} for a general reference. We consider the problem here from the point of view of signal separation: Given a few regions of interests in the brain, using GSVD as a spotlighting tool, can one discern the voltage signal coming from those regions only from the signal due to the activity outside those regions.
This question is in line with the problem in signal processing studied, e.g.,  in \cite{behrens1994signal}. In brain studies, such separation could be useful, e.g., in brain connectivity studies, as well as in monitoring a restricted brain region that contains an epileptic focus that can trigger a seizure. 

\begin{figure}[ht!]
\centerline{
\includegraphics[width=0.5\textwidth]{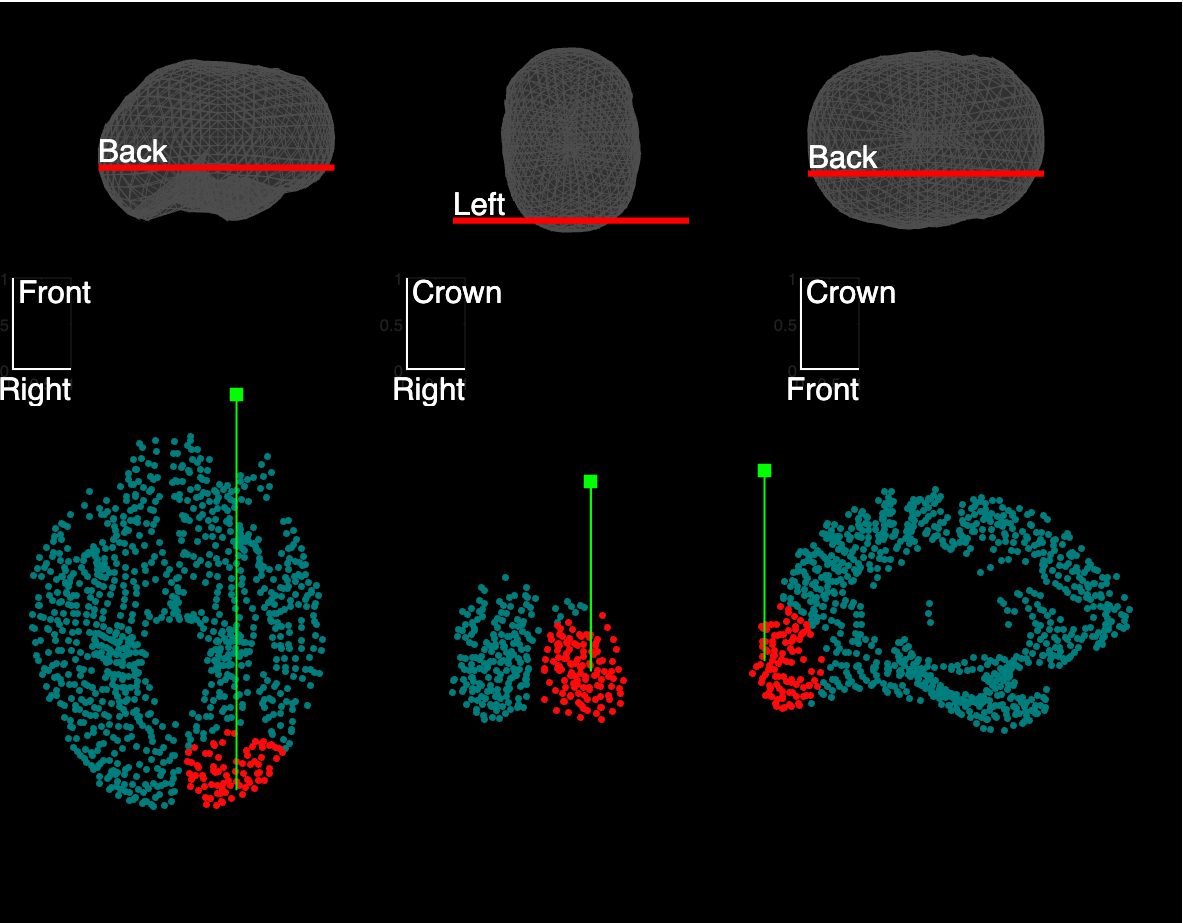}
\includegraphics[width=0.5\textwidth]{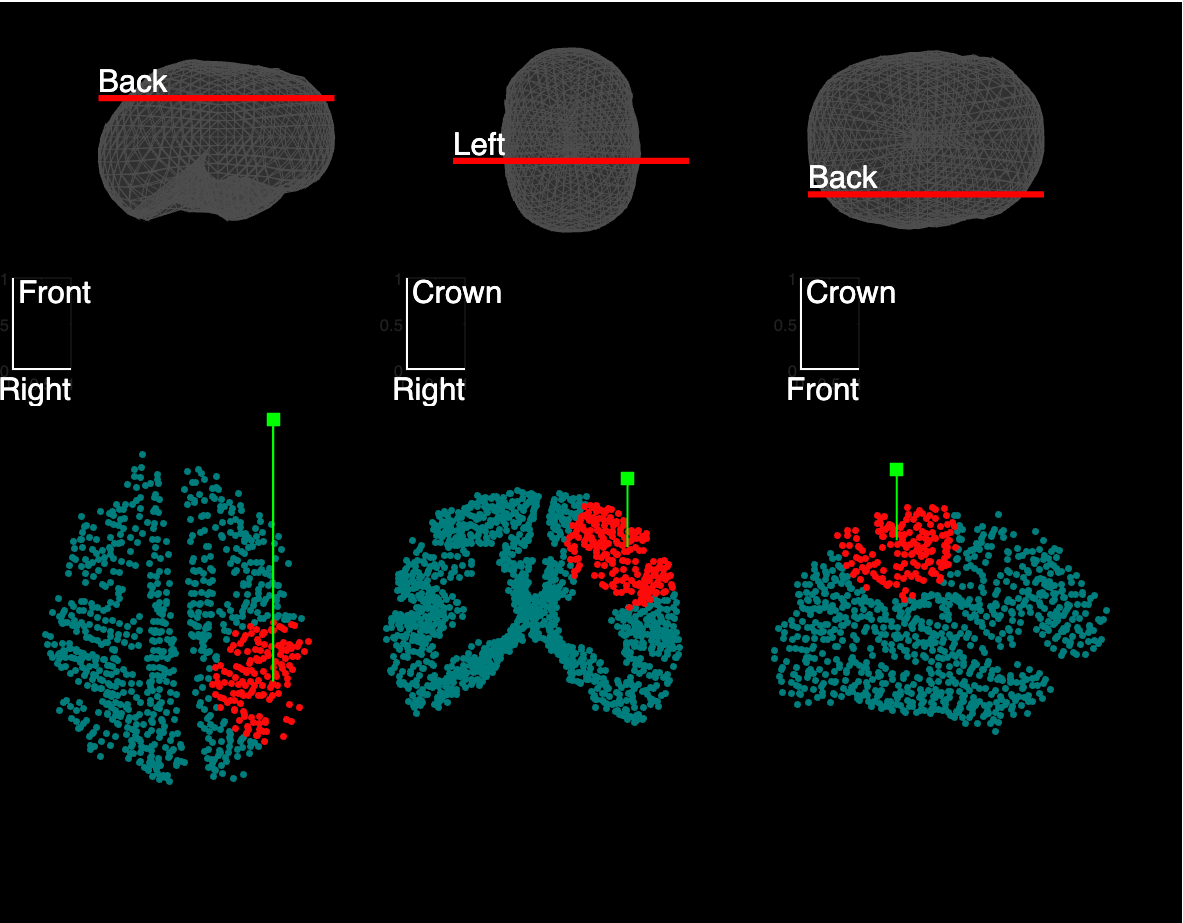}
}  
\caption{Selected regions of interest: On the left, the area indicated in red represents the right visual cortex, and the center of the simulated activity is indicated by the green pinhead. On the right, the region of interest is the right sensory-motor cortex, the center of the simulated activity again indicated with the pinhead.}
\end{figure}\label{fig:brain regions} 
The model correspond to a 256 channel high definition EEG, with a forward BEM based head model with realistic geometry comprising the brain, skull and scalp compartments, and the source space containing 4\,098 locations in each hemisphere, total of 8\, 196 source positions, with average spacing of 4.9 mm. For further details, e.g., on setting the model parameters for the forward model, we refer to \cite{mikulan2020simultaneous,pascarella2023vivo}. For our spotlight study, we select two ROIs, one corresponding to the right visual cortex, and the other corresponding to the right sensory-motor cortex as visualized in Figure~\ref{fig:brain regions}. For the data simulation, we select an active patch with radius 5 mm on both ROIs, comprising of 6 and 5 active dipoles, respectively, oriented normally to the cortical surface. Assuming that the dipole moment of each of the active dipoles in the patch follow the same time course with a random amplitude, we generate the time dependent voltage profiles using the lead field matrix $\mA$. In addition, we add brain noise by selecting randomly 10 dipoles that have a low amplitude time-dependent
activity between 5 and 15 Herz. The ``butterfly plots" of the voltage channels are shown in Figure~\ref{fig:butterfly}. The aim of the source separation is to separate the signal contributions arising from the two ROIs.
\begin{figure}
    \centerline{
    \includegraphics[width=\textwidth]{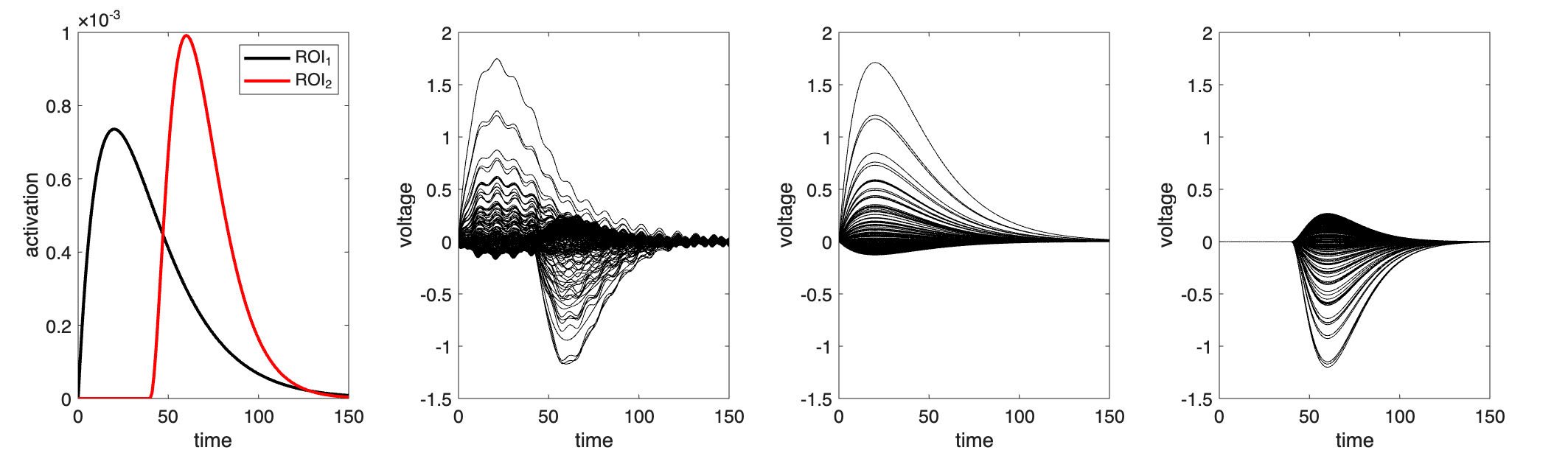}
    }
    \caption{Simulated EEG signals. Left panel shows the time courses of the activities in the two ROI's, the second pane shows the voltage traces of all electrodes of the full stimulated signal. The third panel is the clean contribution from ${\rm ROI}_1$ only, and the last one from ${\rm ROI}_2$ only.}
\end{figure}\label{fig:butterfly}
We start by running the GSVD algorithm without priorsketching. For a given ROI, we split the lead field matrix in two parts, $\mA_1$ corresponding to dipoles in the source space corresponding to the ROI, and $\mA_2$ to those in the rest of the source space. The analysis is similar to both ROIs, and we report the results corresponding to ${\rm ROI}_1$ on the visual cortex. Due to the modest dimensionality of the data space, the computation of the GSVD is relatively light, requiring roughly 2.5 seconds on the equipment described before. 

It turns out that in the present problem, the matrix $\mX_1$ is empty, the matrix $\mX$ comprising only the parts $\mX_\cap$ and $\mX_2$, as is indicated by the plots in Figure~\ref{EEG, no sketch}. For the oblique projection, therefore, we test different splittings of the matrix, as indicated in the referenced image. A split keeping only 10 column vectors to explain the signal arising from the ROI results into smooth voltage traces as the contribution from ${\rm ROI}_2$ as well as the brain noise is largely filtered out, however, part of the signal is also lost which is seen as lowered amplitude of the activity. Increasing the split value to 20 and 30, including more basis vectors to explain the wanted signal, brings in part of the signal from ${\rm ROI}_2$ but also some brain noise. The optimal splitting strategy in this case seems to be to cut out all columns of the part $\mX_2$ and explain the signal in terms of the columns of $\mX_\cap$ only. 
\begin{figure}[ht!]
    \centerline{
    \includegraphics[width=\textwidth]{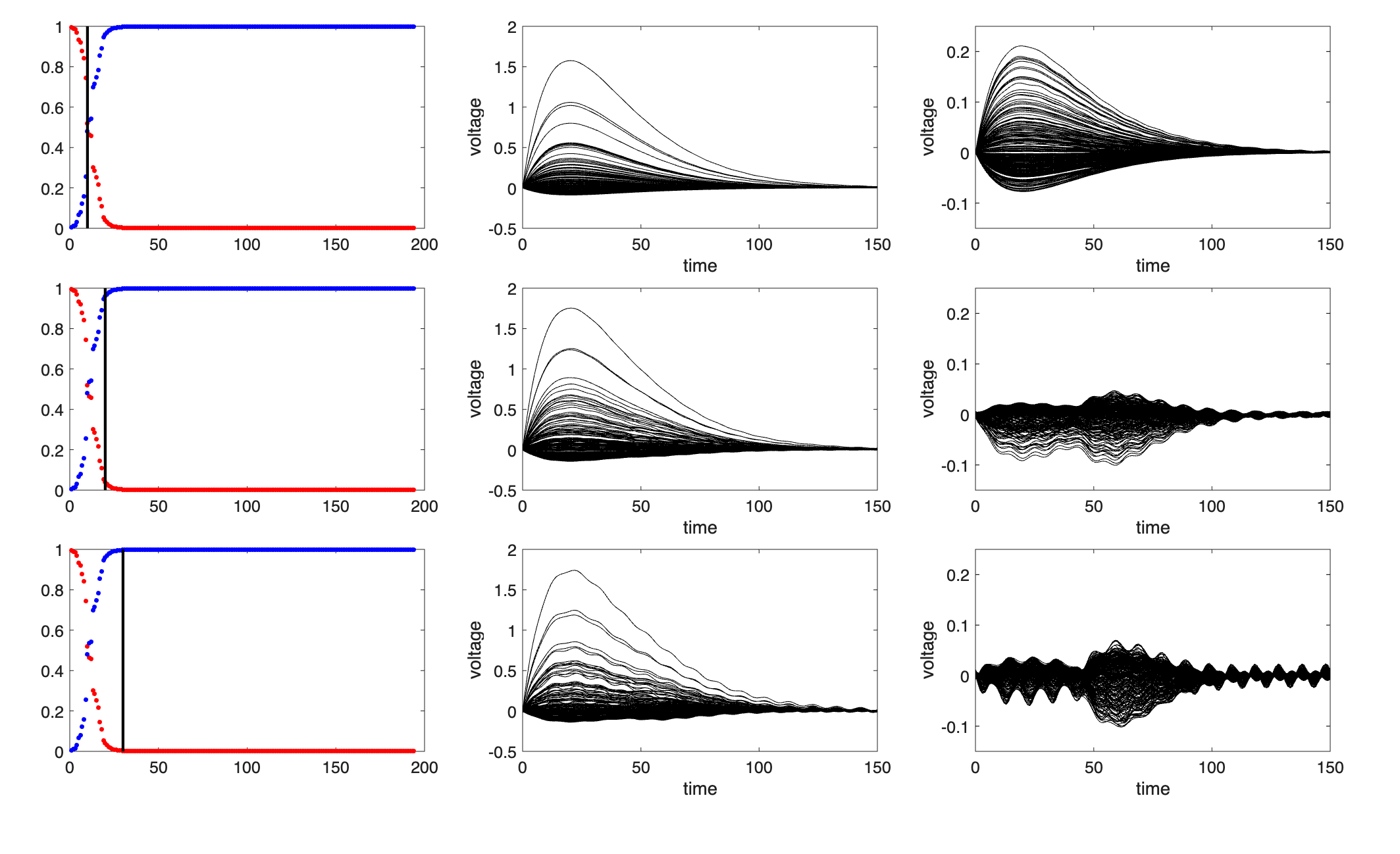}
    }
    \caption{Signal separation of the EEG signals without priorsketching. The left column shows the coefficients $s_j^2$ (red) and $c_j^2$ (blue), and indicates the value $n_{\rm cut}$ where the matrix $\mX$ is cut (black vertical line) to get the oblique projections, the values being  10 (top), 20 (middle) and 30 (bottom). The center column gives the oblique projerctions of the voltages corresponding to this value, and the right column shows the difference between the projected voltages and the clean simulated votages shown in the third panel of Figure~\ref{fig:butterfly}.}
\end{figure}\label{EEG, no sketch}

For the priorsketching, we define a prior model for the activity as follows. First, we define an adjacency matrix $\mC = [c_{jk}]\in\R^{n\times n}$ by setting
$c_{jk} = 1$ if $0<|\br_j-\br_k|<0.5\,{\rm mm}$, else $c_{jk} = 0$, and using this matrix, we define a graph Laplacian $\Delta\in\R^{n\times n}$. Furthermore, we define a Whittle-Mat\'{e}rn model, drawing static activity vectors from the model
\[
 \big(\Delta - \lambda^{-2}\mI_n\big) \ba = W\sim{\mathcal N}(0,\mI_n)
\]
where the correlation length is set to $\lambda = 10$ in units of steps in the graph. To set the dipole directions, we use the anatomical prior model introduced in \cite{calvetti2015hierarchical}: At a given source position $\br_j\in S$, let $\bu\in\R^3$ denote the preferential orientation of the dipole along the neuronal fascicles that we assume to be normal to the cortex, and obtainable from the MRI data. Given an orthonormal triplet $(\bv,\bw,\bu)$, let $\mG\in\R^{3\times 3}$ be the covariance matrix
\[
 \mG = \delta^2(\bv\bv^\mT + \bw\bw^\mT) + \bu\bu^\mT,
\]
where $0<\delta\leq 1$ controls the  amplitude in the directions normal to $\bu$. We postulate a Gaussian prior, drawing the dipole orientations $\widehat\bq\in{\mathbb S}^2$ by
\[
 \bq = \mG^{1/2} \bw, \quad \widehat\bq = \frac{\bq}{\|\bq\|},
\]
where $\bw \sim{\mathcal N}(0, \mI_3)$, thus favoring orientations parallel to $\bu$ without forcing, the level of belief in the normal orientation model is encoded in the parameter $\delta$, with $\delta =1$ corresponding to free orientation. We point out that for the purposes of identifying the effective ranges of the forward matrices, the activity considered here has a zero mean, and the scaling of the activity patterns is irrelevant. 

Having set the prior model, we generate a sample of size 2\,000 and compute the sketched matrices $\widetilde\mA_1$ and $\widetilde \mA_2$ corresponding to partitioning of the source space into ${\rm ROI}_1$ and the rest. The computation of the GSVD with priorsketching is fast, requiring less that 0.2 seconds. Having the matrix $\mX$ computed, we select $n_{\rm cutoff} = 35$ first columns to approximate the range of $\mA_1$ and compute the oblique projection of the signal. The result is shown in Figure~\ref{fig:EEG sketch}. We observe that while the shapes of the projected voltages reproduces well those of the clean signal, the dynamic range lags from the actual one. From the point of view of the EEG applications, the amplitude lag may not be a severe issue, as the absolute amplitude, e.g., in activity detection or source localization is often of secondary importance.

\begin{figure}[ht!]
    \centerline{
    \includegraphics[width=\textwidth]{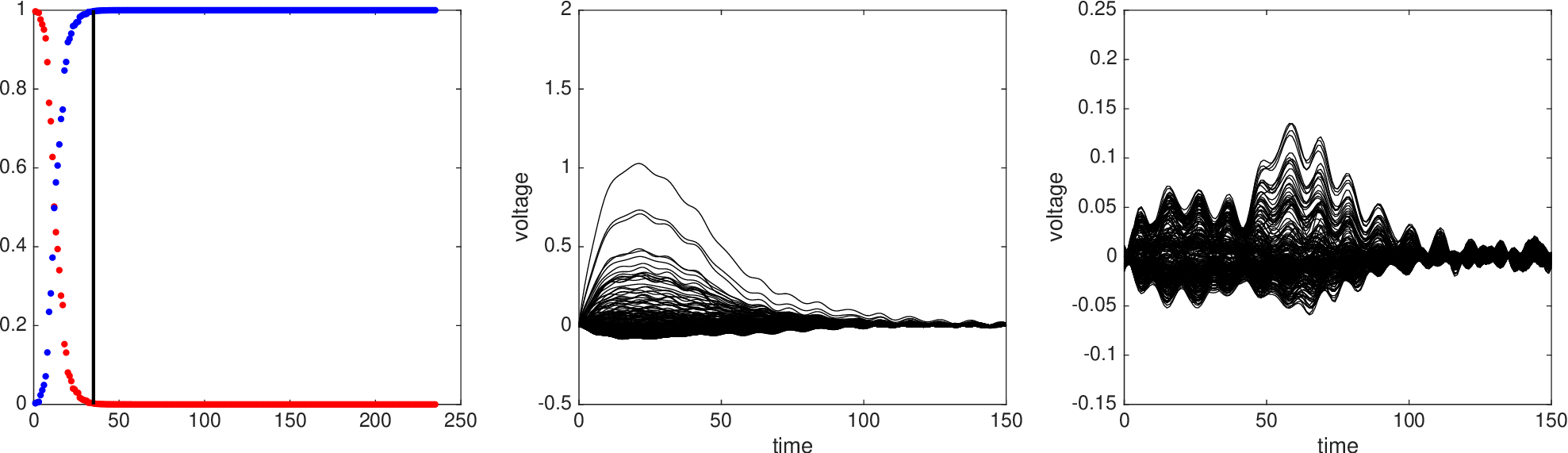}
    }
\caption{Signal separation with priorsketching. The number of samples drawn from the prior is 2\,000, and the number of columns of $\mX$ included in the representation of the range of $\mA_1$ is 35. The projection captures well the shape of the voltage, but lags in dynamic range.}
\end{figure}\label{fig:EEG sketch}
 
 \section{Conclusions}
This article proposes a novel way to analyze the idea of spotlight inversion, a model reduction technique that can be seen as a signal separation technique for filtering out parts of the observed signal. In the spotlight inversion, the signal separation is possible because the forward model reveals the signal and clutter subspaces as ranges of the corresponding operators, and the generalized singular value decomposition provides a very natural tool to analyze those subspaces. Furthermore, we bring the GSVD together with  Bayesian techniques through the concept of priorsketching and Bayesian approximation error analysis. The analysis together with the computed examples suggest that the GSVD is a powerful tool to understand how the signal and clutter subspaces interact, and how they fill the range space of the full forward operator. The generalized singular values give a practical  way to split the range space, and even when the GSVD becomes computationally challenging due to the dimensionality of the problem, the sketching methods can be used to reduce the computational burden. The computed examples indicate that the use of Bayesian models for designing the sketching may bring significant computational advantages. A more comprehensive theoretical analysis of the priorsketching, as well as the use of GSVD together with regularization schemes are possible directions of future research.

\section*{Acknowledgements}
This material is partly based upon work supported by the National Science Foundation under Grant No.
DMS-1929284 while the authors were in residence at the Institute for Computational and Experimental Research in
Mathematics (ICERM) in Providence, RI, during the “Stochastic and Randomized Algorithms in Scientific Computing: Foundations and Applications” semester program. 
D. Calvetti was partly supported by the National Science
Foundation (NSF) grant DMS-2513481, as well as by the Simons Foundation Fellowship. E. Somersalo was partly
supported by the NSF grant  DMS-2513481.

\bibliographystyle{siam} 
\bibliography{biblio}
\end{document}